\documentclass[11pt, a4paper, oneside]{amsart}
\usepackage[utf8]{inputenc}
\usepackage{enumerate}
\usepackage{amsmath}
\usepackage{amsthm}
\usepackage{amsfonts}
\usepackage{amssymb}
\usepackage{mathtools}
\usepackage{amscd}
\usepackage{xcolor}
\usepackage{bm}
\usepackage{url}
\usepackage{tikz-cd}
\usepackage{scalerel}
\usepackage[colorlinks=true]{hyperref}
\usepackage[capitalise]{cleveref}
\usepackage[colorinlistoftodos, textwidth=25mm]{todonotes}
\usepackage{enumitem}
\usepackage{caption}
\usepackage{blkarray}
\usepackage{cases}

\usepackage[margin=30mm]{geometry}
\numberwithin{equation}{section}

\newcommand{\PP}{\mathbb{P}}

\newcommand{\RP}{\mathbb{R}\mathbb{P}}

\newcommand{\FF}{\mathbb{F}}

\newcommand{\HH}{\mathbb{H}}

\newcommand{\NN}{\mathbb{N}}

\newcommand{\RR}{\mathbb{R}}

\newcommand{\TT}{\mathbb{T}}

\newcommand{\KK}{\mathbb{K}}
\renewcommand{\SS}{\mathbb{S}}
\newcommand{\calC}{\mathcal{C}}

\newcommand{\calM}{\mathcal{M}}

\newcommand{\calL}{\mathcal{L}}
\newcommand{\calB}{\mathcal{B}}

\newcommand{\PST}{\mathbb{PST}}
\newcommand{\RTP}{\mathbb{RTP}}

\newcommand\SetOf[2]{\left\{#1\vphantom{#2}\ \colon \ #2\vphantom{#1}\right\}}

\DeclareMathOperator{\conv}{conv}
\DeclareMathOperator{\supp}{supp}

\DeclareMathOperator{\rk}{rk}
\DeclareMathOperator{\rank}{rk}

\DeclareMathOperator{\sign}{sgn} 
\DeclareMathOperator{\val}{val} 
\DeclareMathOperator{\sval}{sval}
\DeclareMathOperator{\tconv}{tconv} 
\DeclareMathOperator{\tcone}{tcone} 
\DeclareMathOperator{\stconv}{stconv}
\DeclareMathOperator{\stcone}{stcone}
\DeclareMathOperator{\MinSupp}{MinSupp}

\DeclareMathOperator{\sep}{sep}
\DeclareMathOperator{\argmax}{argmax}

\DeclareMathOperator{\init}{in}

\DeclareMathOperator{\Cone}{Cone}
\DeclareMathOperator{\Starr}{Star}

\DeclareMathOperator{\rowspn}{rowspan}

\newcommand\cB{{\mathcal B}}
\newcommand\cC{{\mathcal C}}
\newcommand\cD{{\mathcal D}}
\newcommand\cF{{\mathcal F}}

\newcommand\cL{{\mathcal L}}
\newcommand\cM{{\mathcal M}}
\newcommand\cN{{\mathcal N}}

\newcommand\cT{{\mathcal T}}

\newcommand\cV{{\mathcal V}}

\newcommand{\ST}{\mathbb{ST}}
\newcommand{\bbS}{\mathbb{S}}
\newcommand\genPuiseux{\RR[\![ t ]\!]}
\newcommand{\lsum}{\oleft}
\newcommand{\splus}{+1}
\newcommand{\sminus}{-1}
\newcommand{\reorient}[2]{{}_{#2}#1}
\newcommand{\zero}{Z}

\makeatletter
\newcommand{\superimpose}[2]{{\ooalign{$#1\@firstoftwo#2$\cr\hfil$#1\@secondoftwo#2$\hfil\cr}}}
\makeatother
\newcommand{\ttimes}{\hspace{0.3mm}{\mathpalette\superimpose{{\circ}{\cdot}}}\hspace{0.3mm}}
\newcommand{\tplus}{\oplus}

\DeclareMathOperator*{\bigboxplus}{\tikz[baseline,line width=.1ex]{\node[minimum size=1.3em,draw,anchor=base,inner sep=.2ex]{\scalerel*{+}{\sum}};}}

\DeclareFontFamily{U}{matha}{}
\DeclareFontShape{U}{matha}{m}{n}{
  <-5.5> matha5
  <5.5-6.5> matha6
  <6.5-7.5> matha7
  <7.5-8.5> matha8
  <8.5-9.5> matha9
  <9.5-11> matha10
  <11-> matha12
}{}
\DeclareSymbolFont{matha}{U}{matha}{m}{n}
\DeclareFontSubstitution{U}{matha}{m}{n}
\DeclareMathSymbol{\oleft}        {2}{matha}{"68}

\renewcommand{\emph}{\textbf}

\theoremstyle{plain}
\newtheorem{proposition}{Proposition}[section]
\newtheorem{theorem}[proposition]{Theorem}
\newtheorem{lemma}[proposition]{Lemma}
\newtheorem{corollary}[proposition]{Corollary}
\newtheorem*{introtheorem}{Theorem}

\makeatletter
\newtheorem*{rep@theorem}{\rep@title}
\newcommand{\newreptheorem}[2]{%
\newenvironment{rep#1}[1]{%
\def\rep@title{{\bf #2 \ref{##1}}}%
\begin{rep@theorem}}%
{\end{rep@theorem}}}
\makeatother
\newreptheorem{theorem}{Theorem}

\theoremstyle{definition}

\newtheorem{definition}[proposition]{Definition}
\newtheorem{claim}[proposition]{Claim}
\newtheorem{example*}[proposition]{Example}
\newtheorem{remark}[proposition]{Remark}

\DeclareRobustCommand{\qedify}[1]{%
  \ifmmode \quad\hbox{#1}
  \else
    \leavevmode\unskip\penalty9999 \hbox{}\nobreak\hfill
    \quad\hbox{#1}%
  \fi
}
\newenvironment{example}{\begin{example*}\pushQED{\qedify{$\diamondsuit$}}}{\popQED\end{example*}}

\title{The Topology of Real Tropical Linear Spaces}
\author{Jorge Alberto Olarte \and Felipe Rinc\'on \and Ben Smith}

\begin{document}

\begin{abstract}
Real tropical linear spaces refine ordinary tropical linear spaces by retaining sign information alongside valuation data. We prove that every real tropical linear space is a regular CW complex homeomorphic to Euclidean space of the same dimension, and thus its two natural projectivizations are homeomorphic to a sphere and to real projective space. These results hold for arbitrary oriented valuated matroids, including nonrealizable ones and allowing nontrivial valuations. A key step in our proof is to show that the closures of the pieces with prescribed coordinate signs are homeomorphic to closed convex cones. We describe how these pieces fit together, connecting our results with the topological representation theorem for oriented matroids. Along the way, we study geometric and combinatorial aspects of real tropical linear spaces: their polyhedral structure, local behavior, tropical convexity properties, and their recursive deletion-contraction structure in terms of real tropical modifications.   
\end{abstract}

\maketitle

\tableofcontents

\section{Introduction}
\addtocontents{toc}{\protect\setcounter{tocdepth}{1}}

{\em Tropical linear spaces} are fundamental objects in tropical geometry. They arise naturally as tropicalizations of linear subspaces over non-Archimedean valued fields, but they also admit an intrinsic combinatorial description in terms of {\em valuated matroids}, which enrich ordinary matroids with real valuation data. Not every tropical linear space is realizable as the tropicalization of a linear subspace, generalizing the familiar distinction between representable and non-representable matroids. 

Ordinary tropicalization records the valuations of coordinates but forgets their signs. Over a {\em real-closed} field $K$ equipped with a non-Archimedean valuation, the {\em real} tropicalization map refines usual tropicalization by retaining this sign information together with the valuations \cite{alessandrini, realtropicalization}. One can view the resulting signed tropical space $\ST^n$ as being assembled from the tropicalizations of all closed orthants of $K^n$, each equal to $\TT^n = (\RR \cup \{-\infty\})^n$, glued along the coordinate strata corresponding to vanishing coordinates (i.e., equal to $-\infty$). For $S$ a semialgebraic subset of $K^n$, its real tropicalization 
is the resulting polyhedral object in $\ST^n$ obtained by gluing the tropicalizations of the intersections of $S$ with the various orthants.

Applying this construction to a linear subspace of $K^n$ produces a (realizable) {\em real} tropical linear space. In general, real tropical linear spaces are encoded by {\em oriented} valuated matroids, which simultaneously incorporate the valuation data of a valuated matroid and the sign data of an oriented matroid \cite{Molina:2025}. In the trivially valued setting, the construction specializes to what has been called the {\em real Bergman fan} of an oriented matroid. Real tropical linear spaces have been used, for instance, to study real singularities tropically \cite{Tabera:2015, Jurgens:2018}, analyze the homotopy type of the matroid Grassmannian \cite{Giansiracusa:2023}, and describe the signed Goldman--Iwahori space as an inverse limit \cite{KuehnKuhrs:2024}.

\begin{figure}[ht]
\centering
    \begin{minipage}{0.98\textwidth}
    \quad
\raisebox{-0.5\height}{\includegraphics[scale=0.75]{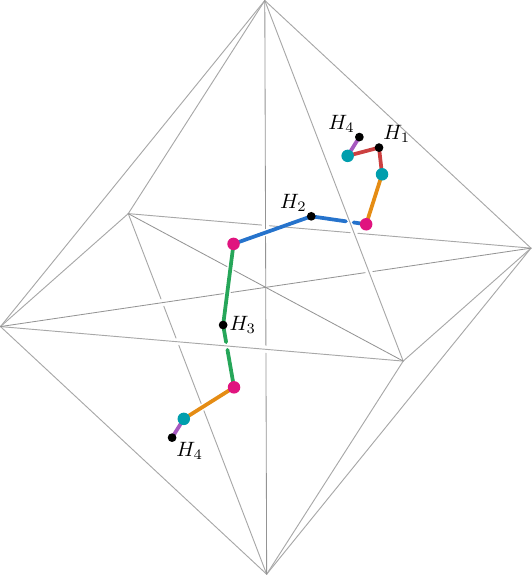}}
\qquad $\xrightarrow{\hspace*{8mm}}$ \qquad
\raisebox{-0.5\height}{\includegraphics[scale=0.75]{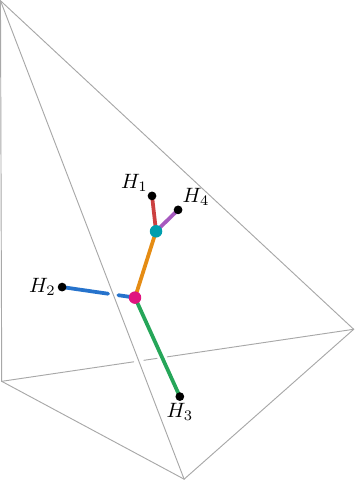}}
\end{minipage}
\caption{A map from a real tropical line in $\RTP^3$ to its underlying tropical line in $\mathbb{TP}^3$.}
    \label{fig:map}
\end{figure}

Forgetting the signs of an oriented valuated matroid produces an underlying valuated matroid, and induces a natural surjection from the corresponding real tropical linear space in $\ST^n$ onto its underlying tropical linear space in $\TT^n$. In this way, a real tropical linear space can be viewed as an ``unfolding'' of its underlying tropical linear space into the various orthants of $\ST^n$, with the way these pieces fit together determined by the orientation data.
After deleting the tropical origin and quotienting by the lineality space $\RR\cdot(1,\dots,1)$, as well as by global sign reversal in the real case, this map descends to real and ordinary tropical projective space. For intuition, \cref{fig:map} illustrates the resulting map from a real tropical line in real tropical projective space $\RTP^3$ to its underlying tropical line in tropical projective space $\mathbb{TP}^3$. After normalizing coordinates, these ambient spaces are represented by a closed octahedron with antipodal boundary points identified and a closed tetrahedron, respectively. Matching colors and labels indicate the images of the various faces.

The topology of real tropical linear spaces has been of interest in the literature, particularly in the trivial valuation case where the underlying tropical linear space is a (Bergman) fan.
Early work of Ardila, Klivans, and Williams identified the fine subdivision of the positive part of the Bergman fan of an oriented matroid with the order complex of its Las Vergnas face lattice, proving that after quotienting this complex is homeomorphic to a sphere \cite[Corollaries~3.5 and~5.3]{ArdilaKlivansWilliams}. 
Later, J\"urgens considered more general $s$-positive Bergman fans associated with arbitrary sign vectors $s$, obtained as the positive Bergman fan of an oriented matroid after reorientation by $s$ \cite[Section~2.2]{Jurgens:2018}.

Celaya later studied real Bergman fans of oriented matroids, incorporating all the \hbox{$s$-positive} Bergman fans into a single polyhedral fan. He identified this fan with the order complex of the ``big face lattice'' of all covectors of the oriented matroid, which implies its topology is that of Euclidean space as a consequence of the topological representation theorem \cite[Chapter~2]{Celaya}. Celaya, Loho, and Yuen subsequently related real Bergman fans of certain oriented matroids to combinatorial patchworking constructions of pseudosphere arrangements \cite[Section~3.4]{CelayaLohoYuen2022}. Rau, Renaudineau, and Shaw established a correspondence between orientations of a matroid and real phase structures on its Bergman fan \cite[Theorem~1.1]{RRSphasestructures}, and with a similar argument concluded that the real Bergman fan of an oriented matroid is homeomorphic to Euclidean space \cite[Proposition~3.4(1)]{RRSpatchworking}.

When we allow non-trivial valuations, the underlying tropical linear spaces need no longer be polyhedral fans, and their combinatorial structure is significantly more complicated. In the case where the real tropical linear space is realizable as the tropicalization of a real analytic family over the punctured disc, the work of Rau, Renaudineau, and Shaw on patchworking in higher codimension implies that, at least in the case where 
the underlying matroid is uniform, the topology of the resulting real tropical linear space in $\ST^n$ is also that of Euclidean space \cite[Theorem~1.2]{RRSpatchworking}. 

\subsection{Our contributions}

Our main theorems extend these topological results to arbitrary real tropical linear spaces, without assumptions of trivial valuation, realizability, or uniformity, as follows. 
For $\mathcal L \subseteq \ST^n$ a real tropical linear space, we consider its projectivization 
$$\PP(\cL) \quad \subseteq \quad \PST^{n-1} := (\ST^n \setminus \{\bm{-\infty}\}) \big/\, \RR \cdot \mathbf 1$$
where we quotient by (positive) tropical scaling, and its real projectivization
$$\RP(\cL) \quad \subseteq \quad \RTP^{n-1} := (\ST^n \setminus \{\bm{-\infty}\}) \big/ \pm \RR \cdot \mathbf 1$$
where we quotient by both positive and negative tropical scaling. 

\begin{reptheorem}{thm:globaltopology}
Any rank-$d$ real tropical linear space $\mathcal L \subseteq \ST^n$ is homeomorphic to $d$-dimensional Euclidean space, and its projectivizations $\PP(\cL)$ and $\RP(\cL)$ are homeomorphic to a sphere and to real projective space, respectively:
\[\cL \,\,\simeq\,\, \RR^{d}, \qquad \quad \qquad \quad
\PP(\cL) \,\,\simeq\,\, S^{d-1}, \qquad \quad \qquad \quad \RP(\cL) \,\,\simeq\,\, \RP^{d-1}.\]
\end{reptheorem}

To achieve the previous result, we identify a regular CW complex structure on any real tropical linear space, based on its coordinate stratification.
For a sign vector $s \in \{-1,0,1\}^n$, we denote by $\ST^s$ the closed coordinate stratum of $\ST^n$ consisting of all points whose sign vector is obtained from $s$ by replacing some non-zero entries by $0$. The following is the key result in our argument, which generalizes the sphericity of positive Bergman complexes of oriented matroids \cite[Corollary 5.3]{ArdilaKlivansWilliams}.
\begin{introtheorem}[\cref{thm:maintopology} and \cref{cor:conepositive}]
For any rank-$d$ real tropical linear space $\mathcal L \subseteq \ST^n$ and any covector $s \in \{-1,0,1\}^n$ of its underlying oriented matroid, the {\em $s$-positive tropical linear space} $\cL^s := \mathcal L \cap \ST^s$ is homeomorphic to a closed convex cone:
\[\cL^s \,\,\,\simeq\,\,\, (\RR_{\geq 0})^{d-\rank(\zero(s))},\] 
where $\zero(s)\subseteq [n]$ is the flat indexing the coordinates of $s$ that are equal to zero.
\end{introtheorem}

Our results connect with the Folkman--Lawrence topological representation theorem: the coordinate hyperplanes of $\ST^n$ restrict to a central arrangement of piecewise-linear pseudohyperplanes on each real tropical linear space $\cL \simeq \RR^d$, whose face sign vectors are precisely the covectors of its underlying oriented matroid; see \cref{rem:topologicalrepresentation}.

As an example of these topological statements, the real projective tropical line $\RP(\cL) \subset \RTP^3$ depicted on the left of \cref{fig:map} is homeomorphic to real projective space $\RP^1$, in agreement with the fact that it corresponds to a rank-$2$ oriented valuated matroid. In fact, its underlying matroid is the uniform matroid $U_{2,4}$, and the
associated projective tropical linear space, shown on the right, is a tree with four leaves. The corresponding affine real tropical line $\cL \subset \ST^4$ is obtained as the infinite cone over the connected double cover of $\RP(\cL)$, hence homeomorphic to $\RR^2$. Its intersection with any of the 16 closed maximal orthants $\ST^s$ of $\ST^4$ is either a polyhedral complex homeomorphic to the closed quadrant $\RR^2 = (\RR_{\geq 0})^{d-\rank(\emptyset)}$ or just the tropical origin, depending on whether $s$ is a covector of the underlying oriented matroid or not.

Our proofs of these topological theorems draw on several geometric and combinatorial properties of real tropical linear spaces and their $s$-positive parts, which we establish in \cref{sec:rtls}.
For a sign vector $s\in\{-1,0,+1\}^n$, the open $s$-positive part $\cL_\circ^s$ consists of the points of $\cL$ with sign vector equal to $s$, while the closed $s$-positive part $\cL^s$ consists of those whose sign vectors can be obtained from $s$ by replacing any number of non-zero entries by zeros.
Our main results in \cref{sec:rtls} are as follows:
\begin{itemize}
    \item We show that the open $s$-positive parts $\cL_\circ^s$ of any real tropical linear space $\cL$ carry a natural polyhedral complex structure governed by the combinatorics of $s$-acyclic initial oriented matroids (\cref{thm:linear+space+s-acyclic}). This unifies the descriptions of ordinary tropical linear spaces as complexes dual to the loopless faces of a matroid subdivision \cite[Proposition~2.3]{SpeyerTLS} with the descriptions of positive Bergman fans in terms of acyclic initial oriented matroids \cite[Theorem~3.4]{ArdilaKlivansWilliams} and their signed analogues \cite[Theorem~2.2.13]{Jurgens:2018}.
    \item We describe the local structure of $\cL_\circ^s$ in terms of $s$-positive Bergman fans (\cref{prop:star}), mirroring the local description of ordinary tropical linear spaces by Bergman fans \cite{SpeyerTLS}.
    \item We show that the open and closed $s$-positive parts $\cL_\circ^s$ and $\cL^s$ are (signed-)tropical convex cones, and characterize the extremal rays of $\cL^s$ (\cref{thm:positiveisconvex}).
    This refines the fact that ordinary tropical linear spaces are tropically spanned by their cocircuits \cite[Theorem~3.8]{MurotaTamura2001}.
    \item We describe how coordinate projections of $\cL$ provide a signed version of a tropical modification, describing $\cL$ as a lifting of the deletion $\cL\setminus e$ that is one-to-one away from the contraction $\cL/e$ (\cref{prop:modification}). This gives a signed analogue of the descriptions of ordinary tropical linear spaces via tropical modifications in \cite[Proposition~2.22]{Shaw:2010} and \cite[Proposition~4.2.12]{Frenk:2013}.
\end{itemize}
Beyond their role in the proofs of our topological theorems, we expect these results to be of interest in their own right, by providing signed counterparts to several fundamental tools from the theory of ordinary tropical linear spaces.

\subsection*{Acknowledgments}
We thank Alex Fink, Georg Loho, Johannes Rau, and Kris Shaw for insightful conversations.
We also acknowledge the support of the Centre for Advanced Study (CAS) in Oslo, Norway, which funded and hosted the Young CAS research project Real Structures in Discrete, Algebraic, Symplectic, and Tropical Geometries (REACTIONS) during the 2021--23 academic years.
B.S. was supported by EPSRC grant EP/X036723/1 and Leverhulme Trust Research Project Grant RPG-2025-315.

\section{Preliminaries}
\addtocontents{toc}{\protect\setcounter{tocdepth}{2}}

\subsection{Hyperfields}

A hyperfield $(\HH, \boxplus, \ttimes)$ is an algebraic structure similar to a field, but where addition is allowed to be a multivalued operation $\boxplus: \HH \times \HH \to 2^\HH$.
Instead of providing the general definition, we limit ourselves to presenting the examples we will need and refer the reader to, for instance, \cite[Section 2.1]{BakerBowler} for a more complete exposition.

The hyperfields we consider in this paper all relate to the algebraic structure of a valued real field.
For concreteness, we work with the field of {generalized real Puiseux series}, defined as follows.
Let ${\rm IncSeq}(\RR)$ denote the set of strictly increasing sequences in $\RR$ that are either finite or tend to infinity.
The field of \emph{generalized real Puiseux series} is
\[
\genPuiseux := \SetOf{\sum_{(\alpha_m) \in {\rm IncSeq}(\RR)} c_{\alpha_m} t^{\alpha_m}}{c_{\alpha_m} \in \RR^\times } \, .
\]
The field $\genPuiseux$ is real closed \cite{GeneralizedPuiseux}, and has a surjective valuation $\val:\genPuiseux^\times \to \RR$ that maps a series to (the negative of) its leading power:
\[
\val \left(\sum c_{\alpha_m} t^{\alpha_m}\right) = -\alpha_0.
\]
By convention, we extend this and say that $\val(0) = -\infty$.
An element of $\genPuiseux$ is \emph{positive} if it is in the set
\[
\genPuiseux_{>0} := \SetOf{\sum c_{\alpha_m} t^{\alpha_m} \in \genPuiseux}{c_{\alpha_0} > 0}.
\]
We can combine this data to obtain the \emph{signed valuation}, which recalls both the sign and valuation of an element:
\begin{equation}
  \label{eq:signed+valuation}
  \begin{array}{cccc} 
    \sval:&\genPuiseux^\times & \longrightarrow & \{-1, +1\} \times\RR\\
    &\sum c_{\alpha_m} t^{\alpha_m} &\longmapsto & (\sign(c_{\alpha_0}),\, -\alpha_0) .
  \end{array}
\end{equation}
Again, we extend this by saying $\sval(0) = -\infty$.

Whenever $F$ is a field and $G$ is a subgroup of the multiplicative group $F^\times$, the set of orbits $F/G$ of the action of $G$ on $F$ by multiplication has a natural hyperfield structure, where an orbit is in the hyperaddition of two other orbits if it is contained in their setwise sum.
We obtain various hyperfields as quotients of $\genPuiseux$ in this way, as we now describe.

The \emph{Krasner hyperfield} 
\[
\KK = \{0, 1\}
\]
is obtained as the quotient $\genPuiseux/\genPuiseux^\times$ where $1$ is the coset of non-zero elements.
Multiplication in this hyperfield is the usual multiplication of real numbers, and hyperaddition is given by $0 \boxplus 0 = \{0\}$, $0 \boxplus 1 = \{1\}$, and $1 \boxplus 1 = \{0, 1\}$.

The \emph{sign hyperfield} 
\[
\bbS = \{0, \splus, \sminus\}
\]
is obtained as the quotient $\genPuiseux/\genPuiseux_{>0}$, where $\splus = \genPuiseux_{>0}$ is the coset of positive elements and $\sminus = -\genPuiseux_{>0}$ is the coset of negative elements.
In this hyperfield, multiplication is the usual multiplication of real numbers, and hyperaddition is given by $0 \boxplus s = \{s\}$ for all $s$, $\splus \boxplus \splus = \{\splus\}$, $\sminus \boxplus \sminus = \{\sminus\}$, and $\splus \boxplus \sminus = \{0, \splus, \sminus\}$.

The (max) \emph{tropical hyperfield} 
\[
\TT = \RR \cup \{-\infty\}
\]
is isomorphic to the quotient $\genPuiseux/G$ where $G= \val^{-1}(0)$ is the set of elements of
valuation $0$, given by the isomorphism $[a] \mapsto \val(a)$.
Multiplication in this hyperfield is equal to usual addition, and hyperaddition is given by 
\[
r \boxplus r' = \begin{cases}
\{\max(r,r')\} &\text{ if } r \neq r',\\
\{r'' : r'' \leq r\} \cup \{-\infty\} &\text{ if } r= r'.
\end{cases}
\]
The additive identity $0_\TT$ is $-\infty$, and the negative of an element $r$ is $r$ itself.
The multiplicative identity $1_\TT$ is $0$, and the multiplicative inverse of an element $r$ is $-r$.
Note our convention on the sign of $\val(a)$; without the initial minus sign, the quotient $\genPuiseux/G$ is naturally the min tropical hyperfield. The two conventions are equivalent, and we use the max convention throughout.

The \emph{signed tropical hyperfield}
\[
\ST := (\{\sminus,\splus\} \times \RR) \cup \{-\infty\}
\]
is isomorphic to the quotient $\genPuiseux/G$ where 
$G = \sval^{-1}((\splus,0))$ is the set of positive elements of valuation $0$.
Multiplication $\ttimes$ is given by 
\begin{align*}
(s, r) \ttimes (s',r') &= (ss',r+r'),\\
-\infty \ttimes -\infty = -\infty \ttimes (s, r) &= -\infty,
\end{align*}
and hyperaddition $\boxplus$ is given by
\begin{align*}
(s, r) \boxplus (s',r') &= \begin{cases}
\{(s,r)\} & \text{ if } r'<r,\\
\{(s',r')\} & \text{ if } r<r',\\
\{(s,r)\} & \text{ if } r = r' \text{ and } s=s',\\
\{(\pm 1,r'') : r'' \leq r\} \cup \{-\infty\} & \text{ if } r = r' \text{ and } s\neq s';
\end{cases} \\
-\infty \boxplus (s, r) &= \{(s,r)\},\\
-\infty \boxplus -\infty &= \{-\infty\}.
\end{align*}
The additive identity $0_\ST$ is the element $-\infty$, and the negative of an element $(s,r)$
is 
\[
-(s,r) = (-s,r).
\]
The multiplicative identity $1_\ST$ is $(\splus,0)$, and multiplicative inverses are given by 
\[
(s,r)^{-1} = (s,-r).
\]

A \emph{hyperfield homomorphism} is a map between hyperfields $f: \HH \to \HH'$ preserving the additive and multiplicative identities and satisfying 
\[
f(x\boxplus_\HH y) \subseteq f(x) \boxplus_{\HH'} f(y) \, , \qquad\qquad f(x \ttimes_\HH y) = f(x) \ttimes_{\HH'} f(y) .
\]
We have natural hyperfield homomorphisms forming the following commutative diagram:
\begin{equation}\label{cd:homomorphisms}
\begin{tikzcd} 
& & \TT \arrow[dr] & \\
\genPuiseux \arrow[r, "\sval"] & \ST \arrow[ur, "\bullet^\TT"] \arrow[dr, "\bullet^\SS"'] & & \KK \\
& & \bbS \arrow[ur] & 
\end{tikzcd}
\end{equation}
The homomorphism $\genPuiseux \to \ST$ is the signed valuation \eqref{eq:signed+valuation}.
From $\ST$, we have the forgetful homomorphisms
\begin{align} \label{eq:homomorphisms}
\bullet^\SS \colon \ST &\longrightarrow \bbS \, , & \bullet^\TT \colon \ST &\longrightarrow \TT \, . \\
(s,a)^\SS &\longmapsto s & (s,a)^\TT &\longmapsto a \nonumber
\end{align}
The remaining arrows are the trivial morphisms, which send all non-zero elements to $1_\KK$.

\begin{remark}
All of the hyperfields we consider in this article are \emph{stringent}, meaning that for any $x, y \in \HH$, $|x \boxplus y| \neq 1$ implies that $y = -x$.
Stringent hyperfields are generally much easier to work with than general hyperfields, as we only get non-singleton sets when summing additive inverses.
A full classification of the stringent hyperfields can be found in~\cite[Proposition 5.1]{BowlerSu}.
\end{remark}

For much of the article, we will be working with elements of $\HH^n$.
Addition in $\HH^n$ is defined coordinatewise: given two elements $a, b \in \HH^n$, their sum $a\boxplus b \in \HH^n$ is
\[
a \boxplus b = \SetOf{c \in \HH^n}{c_i \in a_i \boxplus b_i} \, .
\]
We also define multiplication by scalars coordinatewise: given $x \in \HH^n$ and $\lambda \in \HH$, we have 
\[\lambda\ttimes x =(\lambda\ttimes x_1, \dots, \lambda\ttimes x_n).\]
Informally, one may think of $\HH^n$ as a ``vector space'' over $\HH$.\footnote{Formally, $\HH^n$ lacks the distributivity of scalars that one would need for a vector space: see \cite[Theorem 16]{MM20} and its surrounding discussion. We caution the reader to use this for intuition only.}

Given a set $X \subseteq \HH^n$, we write $\HH^{\times} \ttimes X$ for all (non-zero) scalings of its elements:
\begin{equation} \label{eq:scaling}
\HH^{\times} \ttimes X := \SetOf{\lambda \ttimes x \in \HH^n}{x \in X \text{ and } \lambda \in \HH^\times} \, .
\end{equation}
This will be particularly useful when considering images of matroids, and their associated sets, under hyperfield homomorphisms.

\subsection{Matroids over hyperfields}
Matroids over hyperfields generalize many notions of matroids in the literature.
We now recall some of the basic definitions in this theory, mainly following \cite{BakerBowler}.
We shall define $\HH$-matroids in terms of their Pl\"ucker vectors, but, as with ordinary matroids, there are numerous equivalent definitions.

\begin{definition}
Let $\HH$ be a hyperfield with additive identity $0_\HH$.
A rank-$d$ \emph{Pl\"ucker vector} on $[n]$ is a function 
$p: [n]^d \to \HH$ satisfying: 
\begin{enumerate}
    \item $p$ is not identically $0_\HH$.
    \item $p$ is an alternating function.
    \item (Pl\"ucker relations)\footnote{Often in the literature, one must differentiate between ``strong'' and ``weak'' Pl\"ucker vectors, depending on whether they satisfy all Pl\"ucker relations or just the 3-term relations. As all hyperfields we consider are stringent, these notions coincide for us; see \cite[Corollary 33]{BowlerPendavingh26}.} For any two tuples $(x_1,\dots,x_{d+1})$ and $(y_1, \dots, y_{d-1})$ of elements of $[n]$,
    \[
    0_\HH \,\in\, \bigboxplus_{k=1}^{d+1} \, (-1)^k \ttimes p(x_1,x_2,\dots,\hat x_k,\dots,x_{d+1}) \ttimes p(x_k,y_1,y_2,\dots,y_{d-1}).
    \]
\end{enumerate}
We say that two Pl\"ucker vectors $p_1, p_2$ are equivalent if there is $\lambda \in \HH^\times$ with $p_1 = \lambda \ttimes p_2$.
A rank-$d$ \emph{$\HH$-matroid $\calM$ on ground set $[n]$} is an equivalence class of Pl\"ucker vectors $[p \colon [n]^d \rightarrow \HH]$.
\end{definition}

Note that as $p$ is an alternating function, we only need to record the value it takes on one ordering of a subset to deduce the values on all other orderings.
As such, we can also view it as a function on $\binom{[n]}{d}$, assigning to $\{i_1 < \dots < i_d\}$ the value $p(i_1, \dots, i_d)$.

The collection of subsets $B = \{b_1,\dots,b_d\} \in \binom{[n]}{d}$ for which $p(b_1,\dots,b_d) \neq 0_\HH$ is the collection of bases of an (ordinary) rank-$d$ matroid $\underline \calM$ on $[n]$, which we call the \emph{underlying matroid} of $\calM$.
For any subset $A \subseteq [n]$, we let $\rk(A)$ denote its rank in the underlying matroid $\underline{\cM}$.

An equivalent definition of $\HH$-matroids can be given in terms of its circuits.
Suppose $\calM$ is an $\HH$-matroid with Pl\"ucker vector $p$. 
For a tuple $S = (s_1, s_2, \dots,s_{d+1})$ of elements of $[n]$, let $C_S \in \HH^n$ be the vector with coordinates
 \begin{equation}\label{defcircuit}
  (C_S)_i := 
  \begin{cases}
   (-1)^{j} \ttimes p(s_1, s_2, \dots,\hat s_j, \dots,s_{d+1}) & \text{ if } i = s_j \text{ for some } j,\\
   0_\HH & \text{ otherwise.}
  \end{cases}
 \end{equation}
 The \emph{circuits} $\cC(\cM)$ of $\cM$ are the non-zero scalings of all non-zero $C_S$:
 \[
 \cC(\cM) = \HH^\times \ttimes \SetOf{C_S}{S \in \binom{[n]}{d+1} \text{ and } C_S \neq \bm{0}_\HH} \, .
 \]
One can give an alternative, equivalent definition of $\HH$-matroids in terms of their circuits; for details, see \cite[Definition 3.8]{BakerBowler}.
For our purposes, it suffices to know that $\cC(\cM)$ contains all of the information of $\cM$, along with a couple of additional facts.
Given a circuit $C \in \cC(\cM)$, its support is denoted $\underline{C} = \SetOf{i \in [n]}{C_i \neq 0_\HH }$.
If two circuits $C, C' \in \cC(\calM)$ satisfy $\underline{C} \subseteq \underline{C}'$, then there exists some $\lambda \in \HH^\times$ such that $C' = \lambda \ttimes C$.
Moreover, the circuits of the underlying matroid $\underline{\cM}$ are precisely the supports of the circuits of $\cM$:
\[
\cC(\underline{\cM}) = \SetOf{\underline{C} \subseteq [n]}{C \in \cC(\cM)} \, .
\]

The final equivalent definition of $\HH$-matroids we will give will be in terms of its covectors, for which we need a number of additional notions.
Two vectors $x, y \in \HH^n$ are \emph{orthogonal}, denoted by $x \perp y$, if 
\[
0_\HH \in x_1 \ttimes y_1 \boxplus \dots \boxplus x_n \ttimes y_n.
\]
For a set $X \subseteq \HH^n$, its \emph{orthogonal set} is 
\[
X^\perp := \SetOf{y \in \HH^n}{y \perp x \text{ for all } x \in X}.
\]
Suppose $\calM$ is an $\HH$-matroid with circuits $\calC(\calM) \subseteq \HH^n$.
The \emph{covectors} $\cV^*(\cM)$ of $\cM$ are the collection of tuples orthogonal to the circuits
\[
\cV^*(\cM) := \calC(\calM)^\perp \subseteq \HH^n \, .
\]
As with circuits, the covectors $\cV^*(\cM)$ determine $\calM$, and there is an independent axiom system for $\HH$-matroids in terms of (co)vectors \cite{Anderson:2019}.
This formulation is generally hard to work with, although for stringent hyperfields there is a more explicit axiom system we will utilize later \cite{BowlerPendavingh26}.

To give a second description of covectors, we recall the notion of duality for $\HH$-matroids.
Let $\cM$ be an $\HH$-matroid on $[n]$ of rank $d$.
    Its \emph{dual matroid} $\cM^*$ is the $\HH$-matroid on $[n]$ of rank $n-d$ with the following properties \cite[Theorem 3.20]{BakerBowler}:
    \begin{itemize}
        \item Its Pl\"ucker vector $p^* \colon [n]^{n-d} \rightarrow \HH$ is given by
        \[
        p^*(x_1, \dots, x_{n-d}) = \sign(x_1, \dots, x_{n-d}, x'_1, \dots, x'_d) \ttimes p(x'_1, \dots, x'_{d}) \, ,
        \]
        where $x'_1, \dots, x'_d$ is any ordering of the set $[n] \setminus \{x_1, \dots, x_{n-d}\}$, and the sign $\sign(x_1,\dots,x_{n-d},x'_1,\dots,x'_d)$ is the sign of the permutation taking $(1,\dots,n)$ to $(x_1,\dots,x_{n-d},x'_1,\dots,x'_d)$.
        \item Its circuits are 
        \[
        \cC(\cM^*) = \MinSupp(\cC(\cM)^\perp \setminus \bm{0})
        \]
        where $\MinSupp(S)$ denotes the elements of $S$ of minimal support.
    \end{itemize}
We call $\cC^*(\cM) := \cC(\cM^*)$ the \emph{cocircuits} of $\cM$.
The \emph{vectors} $\cV(\cM)$ of $\cM$ are the covectors of $\cM^*$, i.e. $\cV(\cM) = \cV^*(\cM^*)$.
It follows from these definitions that circuits are the vectors of minimal support, and cocircuits are the covectors of minimal support.
As such, we always have
\[
\cV(\cM)^\perp \subseteq \cC(\cM)^\perp = \cV^*(\cM) \, , \qquad\qquad \cV^*(\cM)^\perp \subseteq \cC^*(\cM)^\perp = \cV(\cM) \, ,
\]
but these inclusions may be strict for general $\HH$-matroids.
For stringent hyperfields, it turns out we have equality.

\begin{theorem}[{\cite[Corollary 33]{BowlerPendavingh26}}]
\label{thm:vector+covector+orth}
    If $\HH$ is a stringent hyperfield and $\cM$ an $\HH$-matroid, then $\cV(\cM)^\perp = \cV^*(\cM)$.
\end{theorem}

\begin{example}
By choosing different hyperfields, matroids over hyperfields specialize to many notions of matroids in the literature, and give us a framework to interpolate between matroids and linear subspaces:
\begin{itemize}
    \item If $\HH = \FF$ is a field, an $\FF$-matroid $\calM$ is the same as a linear subspace of $\FF^n$.
    Its Pl\"ucker vector is a point on the Grassmannian over $\FF$.
    The covectors $\cV^*(\cM)$ of $\calM$ are the points in the subspace of $\FF^n$ associated to $\calM$.
    The circuits $\cC(\cM)$ correspond to the linear forms of minimal support that define the subspace.
    \item If $\HH = \KK$ is the Krasner hyperfield, a $\KK$-matroid $\calM$ is the same as an ordinary matroid.
    Its Pl\"ucker vector encodes the collection of bases of the matroid, and its circuits are the usual circuits of a matroid.
    The covectors of $\calM$ are the collection of subsets of $[n]$ that are a union of cocircuits.
    \item If $\HH = \bbS$ is the sign hyperfield, an $\SS$-matroid $\calM$ is the same as an oriented matroid.
    Its Pl\"ucker vector is the chirotope of the oriented matroid.
    \item If $\HH = \TT$ is the tropical hyperfield, a $\TT$-matroid $\calM$ is the same as a valuated matroid.
    In particular, the covectors $\cV^*(\cM)$ of $\calM$ are the points in the tropical linear space associated to $\calM$. \qedhere
\end{itemize}
\end{example}

Let $f \colon \HH_1 \rightarrow \HH_2$ be a morphism of hyperfields.
If $\cM$ is an $\HH_1$-matroid with Pl\"ucker vector $p$, then
\cite[Corollary 3.41]{BakerBowler} implies that $f$ induces an $\HH_2$-matroid $f_*(\cM)$, whose Pl\"ucker vector and circuits are given by
\begin{equation}\label{eq:push+forward+matroid}
\begin{aligned}
\begin{aligned}
f_*(p) \colon \binom{[n]}{d} &\longrightarrow \HH_2 \\
B &\longmapsto f(p(B))
\end{aligned}
\qquad \text{ and } \qquad&
\cC(f_*(\cM))
= \HH_2^{\times} \ttimes f(\cC(\cM)) \, .
\end{aligned}
\end{equation}
We call $f_*(\cM)$ the \emph{push-forward} of $\cM$.
The covectors of the push-forward are harder to describe.
In general we only have the inclusion
\begin{equation} \label{eq:covector+inclusion}
\cV^*(f_*(\cM)) \supseteq \HH_2^{\times} \ttimes f(\cV^*(\cM)) \, .
\end{equation}
An example where this inclusion is strict can be found in \cite[Example 4.7]{Anderson:2019}.
We will see in \cref{sec:pushforward} that equality holds for the natural homomorphisms from $\ST$ discussed earlier.

We recall the notion of minors for matroids over hyperfields.
For $X \in \HH^n$ and $A \subseteq [n]$, we define $X \setminus A \in \HH^{[n]\setminus A}$ by
\[
(X \setminus A)_i = X_i \qquad \forall i \notin A \, .
\]

\begin{definition}[{\cite[Theorem 3.29]{BakerBowler}}]
Let $\cM$ be an $\HH$-matroid and $A \subseteq [n]$. The \emph{contraction} $\cM/A$ is the $\HH$-matroid on $[n] \setminus A$ with circuits
    \[
    \cC(\cM/A) = \MinSupp\SetOf{C \setminus A}{C \in \cC(\cM)} \setminus \{\bm{0}_\HH\} \, .
    \]
 The \emph{deletion} $\cM \setminus A$ is the $\HH$-matroid on $[n] \setminus A$ with circuits
    \[
    \cC(\cM\setminus A) = \SetOf{C \setminus A}{C \in \cC(\cM) \text{ and } \underline{C} \cap A = \emptyset} \, .
    \]
\end{definition}
In general, deletion and contraction behave poorly for vectors and covectors of matroids over arbitrary hyperfields; see \cite[Section 5.4]{Anderson:2019} for many pathologies.
However, if $\HH$ is a stringent hyperfield, there is an elegant description of them.

\begin{proposition}[{\cite[Theorem 39]{BowlerPendavingh26}}] \label{prop:minors}
    Let $\HH$ be a stringent hyperfield.
    Then
    \begin{align*}
    \cV(\cM/A) &= \SetOf{x \setminus A}{x \in \cV(\cM)} \, , &
    \cV^*(\cM/A) &= \SetOf{x \setminus A}{x \in \cV^*(\cM) \, , \, x_i = 0_\HH \; \forall i \in A} \, . \\
    \cV^*(\cM\setminus A) &= \SetOf{x \setminus A}{x \in \cV^*(\cM)} \, , &
    \cV(\cM\setminus A) &= \SetOf{x \setminus A}{x \in \cV(\cM)\, , \, x_i = 0_\HH \; \forall i \in A} \, .
    \end{align*}
\end{proposition}

Finally, we recall the notions of loops and coloops of matroids over hyperfields.
If $\cM$ is an $\HH$-matroid and $e \in [n]$ an element of its ground set, we say 
\begin{itemize}
    \item $e$ is a \emph{loop} if there exists a circuit $C \in \cC(\cM)$ with $C_e \neq 0_\HH$ and $C_f = 0_\HH$ for all $f \in [n] \setminus e$,
    \item $e$ is a \emph{coloop} if all circuits $C \in \cC(\cM)$ satisfy $C_e = 0_\HH$.
\end{itemize}

\subsection{Oriented matroids}

In this section, we consider some facts that are specific to oriented matroids, or $\SS$-matroids in the language of matroids over hyperfields.

\subsubsection{Combinatorics of oriented matroids}

We first recall an operation on oriented matroids that does not affect their underlying combinatorial structure, in a way we make precise later.
Let $\cM$ be an oriented matroid on $[n]$ and $A \subseteq [n]$.
The \emph{reorientation of $\cM$} with respect to $A$ is the oriented matroid $\reorient{\cM}{A}$ with circuits
\[
\cC(\reorient{\cM}{A}) = \SetOf{\reorient{C}{A}}{C \in \cC(\cM)} \, , \quad \text{ where } \quad (\reorient{C}{A})_i  = \begin{cases}
    -C_i & \text{if } i \in A, \\ C_i & \text{if } i \notin A. 
\end{cases}
\]
Two oriented matroids $\cM_1, \cM_2$ are \emph{reorientation equivalent} if there exists $A \subseteq [n]$ such that $\cM_2 = \reorient{\cM_1}{A}$.

We next consider the structure of covectors of oriented matroids.
Given $X,Y \in \SS$, their \emph{composition} $X \circ Y \in \SS$ is defined as
\[
    X \circ Y := \begin{cases}
        X & \text{if } X \neq 0, \\
        Y & \text{if } X = 0.
    \end{cases}
\]
We extend this operation to any vectors $X,Y \in \SS^n$ by setting $(X \circ Y)_k = X_k \circ Y_k$.

The following theorem gives an axiom system for the covectors of an oriented matroid.
We use the form in \cite{LohoSkomra24}, as it allows a direct comparison with other covector axiom systems used later.
\begin{theorem}[{\cite[Theorem 4.1.1]{BLSWZ99}}]
\label{thm:covectorsoriented}
A set $\cV^* \subseteq \SS^n$ is the set of covectors of an oriented matroid if and only if:
        \begin{enumerate}[label=(L\arabic*),start=0]
        \item $\bm{0} \in \cV^*$, \label{oriented_covector_0}
        \item if $X \in \cV^*$ then $-X \in \cV^*$, \label{oriented_covector_1}
        \item if $X,Y \in \cV^*$ then $X \circ Y \in \cV^*$, \label{oriented_covector_2}
        \item if $X,Y \in \cV^*$ satisfy $X_i = -Y_i \neq 0$, then there exists $Z \in \cV^*$ with $Z \in X \boxplus_\SS Y$ and $Z_i = 0$. \label{oriented_covector_3}
    \end{enumerate}    
\end{theorem}

We can imbue $\SS^n$ with a poset structure defined by 
\[ X \preceq Y \qquad \Longleftrightarrow \qquad X \circ Y = Y \qquad \Longleftrightarrow \qquad X_i \in \{0, Y_i\} \quad \forall i \in [n].\]
We write $X \prec Y$ if $X \preceq Y$ but $X \neq Y$.
This extends to a poset structure on the covectors $\cV^*(\cM)$.
Note that $\bm{0}$ is always a covector, and hence always the unique minimum element.
By adjoining a top element $\hat{1}$ with $X \preceq \hat{1}$ for all $X \in \SS^n$, we obtain a lattice.

\begin{definition}\label{def:big-face-lattice}
    Let $\cM$ be an oriented matroid.
    The \emph{(big) face lattice} of $\cM$ is
    $$\cF(\cM) = (\cV^*(\cM)\cup \{\hat{1}\},\, \preceq).$$
    The maximal elements of $\cV^*(\cM)$ are called \emph{topes}, the set of which is denoted $\cT(\cM)$.
\end{definition}
The face lattice $\cF(\cM)$ captures the underlying combinatorial structure of $\cM$.
For example, if two oriented matroids $\cM_1, \cM_2$ are reorientation equivalent, then their face lattices $\cF(\cM_1) \cong \cF(\cM_2)$ are isomorphic.
In fact, a simple oriented matroid is completely determined by its face lattice up to reorientation \cite[Theorem 4.2.14]{BLSWZ99}.

The face lattice has strong topological properties that will be essential in our later topological arguments.

\begin{theorem}[{\cite[Theorem 4.3.3 and 4.3.5]{BLSWZ99}}] \label{thm:face+lattice+topology}
    Let $\cM$ be an oriented matroid of rank $d$, and $\cF(\cM)$ its big face lattice.
    \begin{enumerate}[label = (\roman*)]
        \item $\cF(\cM) \setminus \{\bm{0}, \hat{1}\}$ is isomorphic to the face lattice of a regular cell decomposition of the $(d-1)$-sphere.
        \item For any tope $T \in \cT(\cM)$, the open interval $(\bm{0},T)$ in $\cF(\cM)$ is isomorphic to the face lattice of a regular cell decomposition of the $(d-2)$-sphere.
    \end{enumerate}
\end{theorem}
\cref{thm:face+lattice+topology}(ii) can be reduced via reorientation and loop deletion to the case where $T = \{\splus\}^n$; in this case, $(\bm{0},T)$ is known as the \emph{Las Vergnas face lattice}.

\subsubsection{Geometry of oriented matroids}

In this section we consider a collection of polyhedral objects associated to an oriented matroid, known as $s$-positive Bergman fans.

In the following, we let $e_1, \dots, e_n$ denote the standard unit vectors in $\RR^n$.

\begin{definition} \label{def:signed+bergman+fan}
    Let $\cM$ be a rank-$d$ oriented matroid on $[n]$ and fix $s \in \{\splus,\sminus\}^n$.
    We say a chain of covectors $V = \{\bm{0} = v_0 \prec v_1 \prec \cdots \prec v_k\}$ is an \emph{$s$-flag} if its maximal element is $v_k = s$.
    To each $s$-flag $V$, we associate the $k$-dimensional polyhedral cone in $\RR^n$
    \begin{align*}
    \sigma_V &= \Cone\Big\{-\sum_{i \colon v_i = 0} e_i\; \colon \; v \in V\Big\} + \RR\cdot (1,\dots, 1) \\ 
    &= \Cone\Big\{\sum_{i \colon v_i \neq 0} e_i\; \colon \; v \in V\Big\} + \RR\cdot (1,\dots, 1) \, .    
    \end{align*}
    The \emph{$s$-positive Bergman fan} of $\cM$ is the $d$-dimensional polyhedral fan obtained as the collection of all $\sigma_V$ as $V$ ranges over all $s$-flags:
    \[
    \cB^s(\cM) = \bigcup_{V \text{ $s$-flag }} \sigma_V \, .
    \]
\end{definition}
In the case where $s = \{\splus\}^n$, the $s$-positive Bergman fan is known simply as the \emph{positive Bergman fan} $\cB^+(\cM)$, introduced in \cite{ArdilaKlivansWilliams}.
This was generalized to the $s$-positive Bergman fan in \cite{Jurgens:2018} under the name `signed Bergman fan'.
They are all special subfans of the Bergman fan of a matroid, introduced in \cite{ArdilaKlivans:2006}.

If $\cM$ contains a loop $e$, i.e., there exists a circuit $C$ supported only on $e$, then $\cB^s(\cM) = \emptyset$: every covector must have $v_e = 0$ to be orthogonal to $C$ and so $s$ is not a covector.
If $\cM$ is loopless, then it is immediate that $\cB^s(\cM) \neq \emptyset$ if and only if $s \in \cT(\cM)$ is a tope of $\cM$.
In this case, an $s$-flag is precisely a chain of covectors in the interval $[\bm{0},s]$ in the face lattice $\cF(\cM)$ of $\cM$.

There are a number of characterizations of the $s$-positive Bergman fan, which require the following notation.
Let $\cM$ be an oriented matroid on $[n]$ and $w \in \RR^n$.
For each signed circuit $C \in \cC(\cM)$, we define the initial signed circuit $C_w$ by
\[
    (C_w)_i = \begin{cases}
    C_i & \text{if } w_i = \max_{j \in \underline{C}}\{w_j\}, \\
    0 & \text{otherwise}.
    \end{cases}
\]
We define $\cM_w$ to be the oriented matroid with circuits
\begin{equation} \label{eq:Mw}
    \cC(\cM_w) = \MinSupp\SetOf{C_w}{C \in \cC(\cM)} \setminus \{\bm 0\} \, .
\end{equation}
For a proof that $\cM_w$ is an oriented matroid, see \cite[Proposition 2.3]{ArdilaKlivansWilliams}; we will later extend this result to include valuations also.

\begin{definition}\label{def:s-acyclic}
    Let $\cM$ be an oriented matroid on $[n]$ and $s \in \{\splus,\sminus\}^n$.
    We say that $\cM$ is \emph{$s$-acyclic} if there is no circuit $C \in \cC(\cM)$ with $C \preceq s$.
    Equivalently, there are no circuits $C \in \cC(\cM)$ with $s \ttimes C \preceq \{\splus\}^n$.
\end{definition}

In the special case where $s = \{\splus\}^n$, an $s$-acyclic oriented matroid is simply known as \emph{acyclic}.
Observe that $\cM$ is $s$-acyclic if and only if the reorientation $\reorient{\cM}{A}$ with $A = \SetOf{i \in [n]}{s_i = \sminus}$ is acyclic.

Finally, given $s \in \SS^n$, we define its positive and negative support sets as
\[
\supp^+(s) = \SetOf{i \in [n]}{s_i = \splus} \, , \quad\qquad \supp^-(s) = \SetOf{i \in [n]}{s_i = \sminus} \, .
\]

\begin{theorem}[{\cite[Theorem 2.2.13]{Jurgens:2018}}] \label{thm:signed+bergman+fan}
    Let $\cM$ be an oriented matroid on $[n]$, $s \in \{\splus,\sminus\}^n$, and $w \in \RR^n$.
    The following are equivalent:
    \begin{enumerate}
        \item $w \in \cB^s(\cM)$,
        \item $\cM_w$ is $s$-acyclic,
        \item for all $C \in \cC(\cM)$, there exists $i \in\supp^+(s \ttimes C)$ and $j \in \supp^-(s \ttimes C)$ such that 
        \[
        w_i = w_j = \max_{k \in \underline{C}}(w_k) \, .
        \]
    \end{enumerate}
\end{theorem}
\cref{thm:signed+bergman+fan} is a direct generalization of \cite[Theorem 3.4]{ArdilaKlivansWilliams} for positive Bergman fans.
This in turn is an oriented analogue of a similar structure theorem for Bergman fans of matroids \cite{ArdilaKlivans:2006}.

Ardila, Klivans, and Williams \cite{ArdilaKlivansWilliams} used the fact that the positive Bergman fan is a geometric realization of the Las Vergnas face lattice to describe its topology, utilizing \cref{thm:face+lattice+topology}.
For completeness, we state an analogous statement for general $s$-positive Bergman fans.
\begin{theorem}[\cite{ArdilaKlivansWilliams}] \label{thm:bergman+topology}
    Let $\cM$ be a rank-d oriented matroid and $s \in \{\splus,\sminus\}^n$.
    If $\cB^s(\cM) \neq \emptyset$ (i.e., if $s$ is a tope of $\cM$) then we have a homeomorphism
    \[
    \cB^s(\cM) \simeq B^{d-1} \times \RR \, ,
    \]
    where $B^{d-1}$ is the open ball of dimension $d-1$.
\end{theorem}
\begin{proof}
    Recall that $\cB^s(\cM)$ is a $d$-dimensional polyhedral fan with $\RR\cdot \bm{1}$ contained in its lineality space.
    Define
    \[
    \widetilde{\cB}^s(\cM) = \cB^s(\cM) \cap \SetOf{x \in \RR^n}{x_1 + \cdots + x_n = 0 \, \text{ and } \, x_1^2 + \cdots + x_n^2 = 1} \, .
    \]
    The space $\cB^s(\cM)$ can be recovered by taking the cone over $\widetilde{\cB}^s(\cM)$ and then the Cartesian product with $\RR \cdot \bm{1}$.

    When $s = \{+1\}^n$, \cite[Corollary 5.3]{ArdilaKlivansWilliams} states that $\widetilde{\cB}^+(\cM)$ is homeomorphic to the $(d-2)$-sphere $S^{d-2}$.
    As the (open) cone over the $(d-2)$-sphere is homeomorphic to $B^{d-1}$, it follows that $\cB^+(\cM) \simeq B^{d-1} \times \RR$.

    To get the statement for other $s \in \{\sminus,\splus\}^n$, let $A = \{i \in [n] \; \colon \; s_i = \sminus\}$.
    For all $w \in \RR^n$, we have $\cM_w$ is $s$-acyclic if and only if $\reorient{\cM}{A}_w$ is acyclic.
    It follows from \cref{thm:signed+bergman+fan} that $\cB^s(\cM) = \cB^+(\reorient{\cM}{A})$, and hence $\cB^s(\cM)\simeq B^{d-1} \times \RR$.
\end{proof}

\section{Real tropical linear spaces} \label{sec:rtls}

In this section we focus on matroids over the signed tropical hyperfield $\ST$, with the aim of generalizing some of the previous results to this context.
We call an $\ST$-matroid an \emph{oriented valuated matroid}.

\begin{definition}
A \emph{real tropical linear space} $\cL \subseteq \ST^n$ of rank $d$ is the set of covectors $\cV^*(\cM)$ of an oriented valuated matroid $\cM$ of rank $d$. We will often write
$$\cL = \cL(\cM) := \cV^*(\cM).$$
By definition, this means that $\cL$ is the set of points $x \in \ST^n$ satisfying the real tropical linear equations
    \[
    -\infty \, \in \, C_1\ttimes x_1 \boxplus \cdots \boxplus C_n\ttimes x_n \quad \text{ for } C \in \cC(\cM) \, .
    \]
\end{definition}

Recall that the covectors of an $\HH$-matroid determine the matroid, hence a real tropical linear space $\cL$ uniquely determines its corresponding oriented valuated matroid $\cM$.
We will sometimes attribute properties of $\cM$ to its real tropical linear space.
For instance, the \emph{real tropical Pl\"ucker vector} of $\cL$ is the Pl\"ucker vector $p$ of $\cM$.

The name is motivated by the following important class of examples, arising as signed valuations of linear subspaces.

\begin{proposition}[{\cite[Proposition 5.12]{Smith24}}]
    Consider the $\genPuiseux$-vector space $\genPuiseux^n$, and let $L \subseteq \genPuiseux^n$ be a $d$-dimensional linear subspace with Pl\"ucker vector $p \in \genPuiseux^{\binom{n}{d}}$.
    Then 
    \[\sval(L) := \SetOf{(\sval(x_1),\dots,\sval(x_n)) \in \ST^n}{(x_1,\dots,x_n) \in L} \, \subseteq \, \ST^n \]
    is a real tropical linear space of rank $d$ with real tropical Pl\"ucker vector $\sval(p) \in \ST^{\binom{n}{d}}$.
    A real tropical linear space of this form $\cL = \sval(L)$ is called \emph{realizable} (over $\genPuiseux$).
\end{proposition}

\begin{example}\label{ex:linear+space}
    Consider the $2$-dimensional linear subspace $L \subset\genPuiseux^4$ given by
    \[
    L = \rowspn
    \begin{bmatrix}
        1 & 0 & -2 & 2 \\
        0 & 1 &-1 & 1-t
    \end{bmatrix} \, .
    \]
    Its corresponding Pl\"ucker vector is (the rescaling class of)
    \[
    p_L = (1 ,\, -1 ,\, 1-t ,\, 2 ,\, -2 ,\, 2t) \,\in\, {\genPuiseux}^{\binom{4}{2}} \, ,
    \]
    which encodes all the maximal minors of the matrix above, indexed in the order 12, 13, 14, 23, 24, 34.
    The orthogonal linear subspace $L^\perp \subset\genPuiseux^4$ is
    \[ L^\perp = \rowspn \begin{bmatrix}
        2 & 1 & 1 & 0 \\
        2 & 1-t & 0 & -1
    \end{bmatrix} \, .\]    
    Up to non-zero scalar multiplication, the linear forms of minimal support vanishing on $L$ are:
    \begin{equation}
    \label{eq:linearforms}
    \, 2Z_1 + Z_2 + Z_3 \, ,\quad \,
    2Z_1 + (1-t)Z_2 -Z_4 \, ,\quad \,
    2tZ_1 - (1-t)Z_3 -Z_4 \, ,\quad \,
    tZ_2 + Z_3 + Z_4 \, .
    \end{equation}

    Now, consider the real tropical linear space $\cL := \sval(L) \subset \ST^4$ obtained as the real tropicalization of $L$. Its Pl\"ucker vector is the signed valuation of $p_L$:
    \[p_\cL = \sval(p_L) = \left( (+1,0),(-1,0),(+1,0),(+1,0),(-1,0),(+1,-1) \right) \quad \in {\ST}^{\binom{4}{2}}\,.\]
    The circuits of (the oriented valuated matroid corresponding to) $\cL$ are obtained by taking the signed valuation of the linear forms in \cref{eq:linearforms} and all their non-zero signed tropical scalings:
    \begin{multline*}
    \cC(\cL) = \ST^\times \cdot \left\{ \, ((+1,0),(+1,0),(+1,0),-\infty), \,\, ((+1,0),(+1,0),-\infty,(-1,0)) \right. , \\
    \left. ((+1,-1),-\infty,(-1,0),(-1,0)), \,\, (-\infty,(+1,-1),(+1,0),(+1,0)) \, \right\} \,.        
    \end{multline*}
    The real tropical linear space $\cL$ is equal to both the space of points in $\ST^4$ orthogonal to the four circuits listed above, and to the set of coordinatewise signed valuations of points in $L$.
    
    \cref{fig:realtls} depicts the slice $\cL \cap \{x_4=(+1,0)\}$, using the identification of $\ST^4 \cap \{x_4 = (+1,0)\} \cong \ST^3$ with $\RR^3$ induced by the map $h:\ST \to \RR$ given by $h((\sigma,w))=\sigma \exp(w)$ and $h(-\infty)=0$. Its six vertices correspond to the points
    \begin{align*}
    A&=\bigl((-1,1),(+1,1),(-1,0),(+1,0)\bigr),&
    B&=\bigl((-1,0),(+1,0),(-1,0),(+1,0)\bigr),\\
    C&=\bigl((+1,0),(+1,0),(-1,0),(+1,0)\bigr),&
    D&=\bigl((+1,0),(-1,0),(-1,0),(+1,0)\bigr),\\
    E&=\bigl((+1,1),(-1,1),(-1,0),(+1,0)\bigr),&
    F&=\bigl((+1,1),(-1,1),(+1,0),(+1,0)\bigr).
    \end{align*}
    Additionally, the points $H_i$ mark the intersections of this slice with the coordinate hyperplanes $x_i=-\infty$, which become $x_i=0$ in $\RR^3$:
    \begin{align*}
    H_1 &= \bigl(-\infty,(+1,0),(-1,0),(+1,0)\bigr),\\
    H_2 &= \bigl((+1,0),-\infty,(-1,0),(+1,0)\bigr),\\
    H_3 &= \bigl((+1,1),(-1,1),-\infty,(+1,0)\bigr).
    \end{align*}
    The full real tropical linear space $\cL$ is obtained by first adjoining to this slice the point at infinity corresponding to 
    \[ H_4 = \bigl((+1,1),(-1,1),(+1,0),-\infty\bigr),\]
    and then taking all signed tropical scalar multiples.  
    Note that $H_1, \dots, H_4$ and their non-zero scalings are the covectors of minimal support, hence they are the cocircuits of $\cL$. We will return to this example throughout the section. 
    \begin{figure}[ht]
        \centering
        \includegraphics[scale=1]{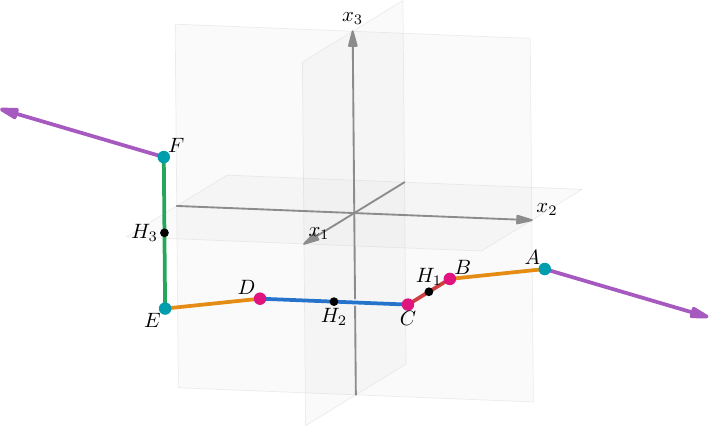}
        \caption{An affine slice of a rank-$2$ real tropical linear space, living in $\ST^4 \cap \{x_4 = (+1,0)\} \cong \ST^3 \simeq \RR^3$.}
        \label{fig:realtls}
    \end{figure}
\end{example}

\subsection{Covectors and composition}

Covectors of general $\HH$-matroids have a `cryptomorphic' axiomatization due to Anderson \cite{Anderson:2019}; however, it is rather technical and quite unlike other existing covector axiom systems.
Oriented valuated matroids have a simpler covector axiom system due to Bowler and Pendavingh \cite{BowlerPendavingh26}, generalizing that of oriented matroids presented in \cref{thm:covectorsoriented}.
This gives an alternate axiomatization of real tropical linear spaces in terms of their convexity properties. 

To state these axioms, we consider the following (single-valued) non-commutative binary operation.
Given two $x,y \in \ST$, we define their {\bf left sum} to be
\[
x \lsum y = \begin{cases} x & \text{if } x^\TT = y^\TT, \\ x \boxplus y & \text{otherwise}; \end{cases}
\]
and extend this to vectors $x,y \in \ST^n$ coordinatewise: $(x \lsum y)_k = x_k \lsum y_k$.

\begin{theorem}[{\cite[Theorem 42]{BowlerPendavingh26}}] \label{thm:covectorsorientedvaluated}
    A subset $\cL \subseteq \ST^n$ is a real tropical linear space if and only if 
    \begin{enumerate}[label=(V\arabic*),start=0]
        \item $-\bm{\infty} \in \cL$, \label{covector_0}
        \item if $v \in \cL$ then $\lambda \ttimes v \in \cL$ for all $\lambda \in \ST$, \label{covector_1}
        \item if $v,w \in \cL$ then $v \lsum w \in \cL$, \label{covector_2}
        \item if $v,w \in \cL$ satisfy $v_i = -w_i \neq -\infty$, then there exists $z \in \cL$ such that $z_i = -\infty$ and $z \in v \boxplus w$. \label{covector_3}
    \end{enumerate}
\end{theorem}

\begin{example}\label{ex:covector}
Let $L \subseteq \genPuiseux^n$ be a linear subspace.
Each of the covector axioms reflects a property of $L$ under the signed valuation map.
Since $L$ is linear, it contains the zero vector and is closed under scalar multiplication: these properties imply \ref{covector_0} and \ref{covector_1} immediately.

For \ref{covector_2}, we consider $x, y \in L$ and take a `small' step along the line segment from $x$ to $y$.
As $L$ is convex, this new point must also be contained in $L$.
However, as $\genPuiseux$ is non-Archimedean, there is some ambiguity as to what a `small' step is.
Let $\epsilon = 1/N > 0$ for some sufficiently large $N \in \NN$ and consider the point $(1-\epsilon)x + \epsilon y \in L$.
While $\epsilon$ can be an arbitrarily small real number, it is still larger than any Puiseux series with positive leading power.
Taking the signed valuation of this point, we see that
\[
\sval((1- \epsilon)x + \epsilon y) = \sval(x) \lsum \sval(y) \, .
\]
Returning to \cref{ex:linear+space}, we can see a concrete example of this.
Let
\[
d = (1,-1,-1,1+t) \, , \qquad\qquad f = (t^{-1}, -2t^{-1}-1, 1,1+t) \, .
\]
It can be verified from \eqref{eq:linearforms} that $d$ and $f$ are both points in $L \subset \genPuiseux^4$.
Furthermore, observe that we have $D = \sval(d)$ and $F = \sval(f)$.
As $L$ is convex, we can take an `$\epsilon$-step' along the line segment from $d$ to $f$ to hit the point
\begin{align*}
e = (1- \epsilon)d + \epsilon f =  (\epsilon t^{-1} + 1 - \epsilon, -2 \epsilon t^{-1} - 1, -1 + 2\epsilon, 1 +t) \in L \, .
\end{align*}
Note that $\sval(e) = E = D \lsum F$.

Finally for \ref{covector_3}, let $x,y \in L$ satisfying $\sval(x_i) = -\sval(y_i)$.
After rescaling, we can assume that $x_i = -y_i$. 
As $L$ is closed under sums, the point $z = x+y$ is in $L$ and has $z_i = 0$.
As $\sval$ is a hyperfield homomorphism, it follows that $\sval(z_i) = - \infty$ and $\sval(z_k) \in \sval(x_k) \boxplus \sval(y_k)$ for all $k \neq i$.

As a concrete example of this, recall that $d_3 = -f_3$.
As such, the point
\[
z = d + f = (t^{-1}+1, -2t^{-1} - 2, 0, 2 + 2t)
\]
is in $L$.
Its image in $\cL$ is
\[
\sval(z) = ((+1,1),(-1,1), -\infty, (+1,0)) \in D \boxplus F \, ,
\]
which is the point $H_3$ on the coordinate hyperplane $x_3 = -\infty$.
\end{example}

\subsection{Push-forwards } \label{sec:pushforward}

Recall that to each oriented valuated matroid $\cM$ with Pl\"ucker vector $p$, we can associate both an underlying oriented matroid $\cM^\SS$ and an underlying valuated matroid $\cM^\TT$ as push-forwards via the forgetful morphisms \eqref{eq:homomorphisms}.
As in \eqref{eq:push+forward+matroid}, their Pl\"ucker vectors and circuits are
\begin{align*}
    p^\SS \colon &\binom{[n]}{d} \rightarrow \SS \, , \quad B \mapsto (p(B))^\SS, \qquad & p^\TT \colon \binom{[n]}{d} \rightarrow \TT \, , \quad B \mapsto (p(B))^\TT,\\
    \cC(\cM^\SS) &= \SetOf{C^\SS \in \SS^n}{C \in \cC(\cM)}, & \cC(\cM^\TT) = \SetOf{C^\TT \in \TT^n}{C \in \cC(\cM)}.
\end{align*}

Recall from \eqref{eq:covector+inclusion} that given an $\HH_1$-matroid $\cM$ and a morphism $f \colon \HH_1 \rightarrow \HH_2$, we have the containment of covectors $\HH_2^{\times} \ttimes f(\cV^*(\cM)) \subseteq \cV^*(f_*(\cM))$, although in general this is not an equality.
In this subsection we show that this is an equality for the forgetful morphisms $\bullet^\SS$ and $\bullet^\TT$.
This means that, given a real tropical linear space $\cL$, the sets
\begin{align*}
    \cL^\SS &:= \SetOf{v^\SS \in \SS^n}{v \in \cL} \, , &
    \cL^\TT &:= \SetOf{v^\TT \in \TT^n}{v \in \cL}
\end{align*}
are, respectively, the covectors of the oriented matroid $\cM^\SS$ and the tropical linear space associated to the valuated matroid $\cM^\TT$.

We first note a useful lemma which states that if $\HH_2^{\times} \ttimes f(\cV^*(\cM))$ is the set of covectors of a matroid, that matroid must be $f_*(\cM)$.

\begin{lemma}\label{lem:covector+pushforward}
    Let $f \colon \HH_1 \rightarrow \HH_2$ be a morphism of hyperfields and $\cM$ an $\HH_1$-matroid.
    Then $\HH_2^{\times} \ttimes f(\cV^*(\cM))$ is the set of covectors of some $\HH_2$-matroid if and only if $\HH_2^{\times} \ttimes f(\cV^*(\cM)) = \cV^*(f_*(\cM))$.
\end{lemma}
\begin{proof}
    The `if' direction is immediate.
    For `only if', let $\cN$ be the matroid with $\cV^*(\cN) = \HH_2^{\times} \ttimes f(\cV^*(\cM))$.
    The cocircuits $\cC^*(\cN)$ of $\cN$ are the non-zero elements of $\cV^*(\cN)$ of minimal support, which are precisely 
    \[
    \HH_2^{\times} \ttimes f(\cC^*(\cM)) = \SetOf{\lambda\ttimes f(D)}{D \in \cC^*(\cM) \, \text{ and } \, \lambda \in \HH_2^\times} \, .
    \]
    By \eqref{eq:push+forward+matroid}, these are $\cC^*(f_*(\cM))$, hence $\cN = f_*(\cM)$.
\end{proof}

\begin{proposition} \label{prop:pushforward-covectors}
    Let $\cL(\cM) \subseteq \ST^n$ be a real tropical linear space with associated oriented valuated matroid $\cM$.
    Then
    \[
    \cL^\SS = \cV^*(\cM^\SS) \, , \qquad \qquad \qquad \cL^\TT = \cV^*(\cM^\TT) \, .
    \]
\end{proposition}

\begin{proof}
    Note that as $\bullet^\SS$ and $\bullet^\TT$ are surjective, it immediately follows that
    \begin{align*}
    \cL^\SS &= \SetOf{\lambda \ttimes v^\SS}{v \in \cL \, , \, \lambda \in \SS^\times} \, , & \cL^\TT &= \SetOf{\lambda \ttimes v^\TT}{v \in \cL \, , \, \lambda \in \TT^\times} \, .
    \end{align*}
    Hence by \cref{lem:covector+pushforward}, it suffices to show that $\cL^\SS$ and $\cL^\TT$ form the covectors of an oriented and valuated matroid respectively.
    We do this by showing they satisfy their respective covector axioms.

    Recall the axioms for covectors of oriented matroids from \cref{thm:covectorsoriented}; we show that $\cL^\SS$ satisfies these.
    The axioms \ref{oriented_covector_0} and \ref{oriented_covector_1} follow directly from \ref{covector_0} and \ref{covector_1}, using that $\bullet^\SS$ is a homomorphism.
    For \ref{oriented_covector_2}, recall that $\circ$ is defined as 
    \[
    (X \circ Y)_i = \begin{cases}
        X_i & \text{if } X_i \neq 0, \\
        Y_i & \text{if } X_i = 0.
    \end{cases}
    \]
    Fix $X, Y \in \cL^\SS$ and take $x,y \in \cL$ such that $x^\SS = X$ and $y^\SS = Y$.
    Pick a sufficiently large scalar $\lambda \in \RR$ such that $((+1,-\lambda) \ttimes y_i)^\TT < x_i^\TT$ for all $i \in \supp(x)$.
    By \ref{covector_2}, we have $w = x \lsum (+1,-\lambda) \ttimes y$ is contained in $\cL$.
    Moreover by construction, we have $w^\SS = X \circ Y$ is contained in $\cL^\SS$.
    
    For \ref{oriented_covector_3}, again take $x, y \in \cL$ such that $x^\SS = X$ and $y^\SS = Y$ and that (up to rescaling) $x_i = -y_i$.
    Applying \ref{covector_3} gives the existence of $z \in \cL$ such that $z_i = -\infty$ and $z \in x \boxplus y$, hence $Z = z^\SS$ satisfies the conditions of \ref{oriented_covector_3}.

    By \cite{MurotaTamura2001}, a set $\cV^* \subseteq \TT^n$ is the covectors of a valuated matroid if and only if:
    \begin{enumerate}[label=(T\arabic*),start=0]
        \item $-\bm{\infty} \in \cV^*$, \label{tropical_covector_0}
        \item if $X \in \cV^*$, then $\lambda \ttimes_\TT X \in \cV^*$ for all $\lambda \in \TT$, \label{tropical_covector_1}
        \item if $X,Y \in \cV^*$, then $\max(X,Y) \in \cV^*$, \label{tropical_covector_2}
        \item if $X,Y \in \cV^*$ such that $X_i = -Y_i \neq -\infty$, then there exists $Z \in \cV^*$ with $Z \in X \boxplus_\TT Y$ and $Z_i = -\infty$. \label{tropical_covector_3}
    \end{enumerate}
    The proof that $\cL^\TT$ satisfies these axioms is very similar to the previous argument, just adapted from $\SS$ to $\TT$.
\end{proof}

\begin{example}\label{ex:pushforward}
    An example of the surjective map $\cL \to \cL^\TT$ in the case $\cL$ is a rank-$2$ real tropical linear space in $\ST^4$ was shown earlier in \cref{fig:map}, where both sides depict projective pictures. 

    For an example of the surjective map $\cL \to \cL^\SS$, consider the real tropical linear space discussed in \cref{ex:linear+space}. The map sends a point in $\cL$ to the sign vector that records its position with respect to the four coordinate hyperplanes. The resulting set of covectors thus correspond to an orientation of the uniform matroid $U_{2,4}$, represented by the arrangement of the four pseudo-hyperplanes $x_i = 0$ restricted to the real tropical linear space $\cL \simeq \RR^2$. The projectivization of this is shown in \cref{fig:pseudohyperplanes}, with labels matching the ones in \cref{ex:linear+space}. We will see in \cref{sec:topology} that this is a general fact, as real tropical linear spaces are always homeomorphic to Euclidean space $\RR^d$.
    \begin{figure}[ht]
        \centering
        \includegraphics[scale=0.6]{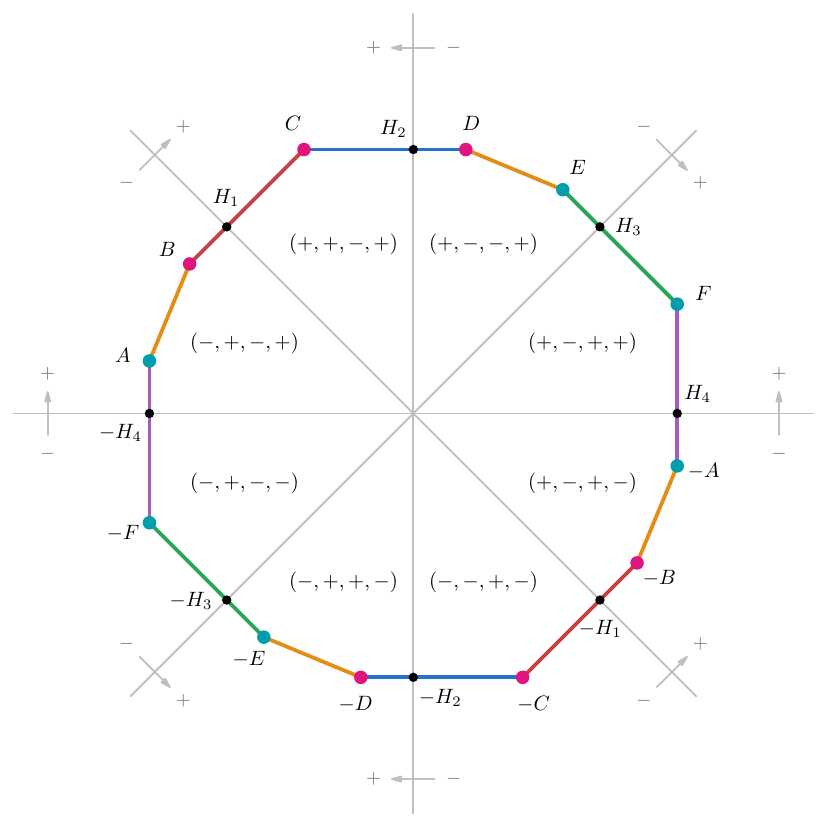}
        \caption{The restrictions of the $4$ coordinate hyperplanes to the real tropical linear space $\cL(\cM)$ in \cref{fig:realtls} provide a representation of the underlying oriented matroid $\cM^\SS$.}
        \label{fig:pseudohyperplanes}
    \end{figure}
\end{example}

\subsection{Initial oriented matroids and polyhedral structure} \label{sec:initial+matroid}

We now turn our attention to the polyhedral structure of real tropical linear spaces.
Ordinary tropical linear spaces have a polyhedral complex structure determined by initial matroids, which record local data about which Pl\"ucker coordinates are maximal.
We shall see that real tropical linear spaces have a similar polyhedral complex structure determined by initial {\it oriented} matroids, which record both the Pl\"ucker coordinates that are maximal and their signs.

We first describe the sign stratification of signed tropical space $\ST^n$.
Given a sign vector $s \in \bbS^n$, we denote its zero and non-zero coordinates by
$$Z(s) = \SetOf{i}{s_i = 0}\,, \qquad \qquad \qquad N(s) = \SetOf{i}{s_i \neq 0}\,.$$
We define the open and closed strata of $\ST^n$ as
\begin{equation}
    \begin{aligned} 
    \ST^s_\circ &:= \SetOf{x \in \ST^n}{x^\SS = s} \,\cong\, \RR^{N(s)} \, ,\\
    \ST^s &:= \SetOf{x \in \ST^n}{x^\SS \preceq s} \,\cong\, \TT^{N(s)} \, ;
\end{aligned}
\label{eq:charts}
\end{equation}
where the isomorphisms are given by the forgetful morphism $x \mapsto x^\TT$ that ignores signs.
Since each open stratum $\ST^s_\circ$ is isomorphic to Euclidean space, we can consider polyhedra and polyhedral complexes in it.

\begin{definition}\label{def:s-positive}
Let $\cL \subseteq \ST^n$ be a real tropical linear space and $s \in \SS^n$. 
The open (resp. closed) \emph{$s$-positive part} of $\cL$ is its restriction to the open (resp. closed) stratum indexed by $s$, i.e.
\[
\cL_\circ^s := \cL \cap \ST_\circ^s \,\subseteq\, \RR^{N(s)} \,, \qquad \qquad \cL^s := \cL \cap \ST^s \,\subseteq\, \TT^{N(s)} \, .
\]
\end{definition}
We use this name to emphasize a connection to $s$-positive Bergman fans: this will be made explicit in \cref{sec:local+behaviour}.

An immediate corollary of \cref{prop:pushforward-covectors} is that the open $s$-positive part of $\cL$ is non-empty if and only if $s$ is a covector of the associated oriented matroid.
\begin{corollary}\label{cor:Ls-non-empty-s-covector}
    Let $\cL \subseteq \ST^n$ be a real tropical linear space with oriented valuated matroid $\cM$, and let $s \in \SS^n$. Then
    $$\cL_\circ^s \neq \emptyset \qquad \Longleftrightarrow \qquad s \in \cV^*(\cM^\SS).$$
\end{corollary}

The remainder of this subsection is dedicated to defining a polyhedral complex structure on each $\cL_\circ^s$.
As $\ST^s_\circ \cong \RR^{N(s)}$, we will often drop signs and just refer to points in $\RR^{N(s)}$.
The key tool in defining the polyhedral complex structure will be initial matroids.

\begin{definition} \label{def:initial+matroid}
    Let $\cM$ be an oriented valuated matroid with Pl\"ucker vector $p \colon \binom{[n]}{d} \rightarrow \ST$.
    Given $v \in \RR^n$, we define the \emph{initial matroid} $\init_v(\cM)$ to be the oriented valuated matroid with Pl\"ucker vector
    \begin{align*}
    \init_v(p) \colon \binom{[n]}{d} &\rightarrow \ST \, , &
    B &\mapsto \begin{cases}
        p(B) & \text{if } B \in \argmax\limits_{A \in \binom{[n]}{d}}\left(p^\TT(A) - \sum\limits_{i \in A} v_i\right), \\
        -\infty & \text{otherwise.}
    \end{cases}
\end{align*}
The circuits of $\init_v(\cM)$ are described as follows.
For each circuit $C \in \cC(\cM)$, we define its \emph{initial circuit} $\init_v(C) \in \ST^n$ to be
\[
(\init_v(C))_i = \begin{cases}
    C_i & \text{if } i \in \argmax_{j \in [n]}(v_j + C^\TT_j), \\
    -\infty & \text{otherwise.}
\end{cases}
\]
The circuits of $\init_v(\cM)$ are precisely
\[
\cC(\init_v(\cM)) = \MinSupp \bigl(\SetOf{\init_v(C)}{C \in \cC(\cM)} \setminus \{ \bm{-\infty} \}\bigr) \, .
\]
The claims that $\init_v(p)$ defines an oriented valuated matroid with the described circuits are proved in \cite[Proposition 3.3 and Theorem 3.12]{Smith24}.
\end{definition}

Observe that, in our convention, $\init_v(p)$ only changes the support of $p$; all finite values remain the same.
The same holds for the circuits of $\init_v(\cM)$.
Unlike elsewhere in the literature, we have defined the initial matroid $\init_v(\cM)$ to still be an $\ST$-matroid.
This carries a lot of redundant information: we will frequently restrict to $\init^{\SS}_v(\cM)$ and $\init^{\TT}_v(\cM)$, the underlying oriented and valuated initial matroids.

\begin{remark}
We can define $\init_v(p)$ for an arbitrary function $p \colon \binom{[n]}{d} \rightarrow \ST$, though generally it will not be an oriented valuated matroid.
In fact, \cite{CelayaLohoYuen2024} gave a characterization of oriented valuated matroids in terms of initial matroids:
a function $p \colon \binom{[n]}{d} \rightarrow \ST$ is a real tropical Pl\"ucker vector if and only if $\init^\SS_v(p)$ is the Pl\"ucker vector of an oriented matroid for all $v \in \RR^n$.
\end{remark}

Fix a sign vector $s \in \SS^n$ with $Z(s) = \emptyset$, and consider $\ST^s_\circ \cong \RR^n$.
Given an oriented valuated matroid $\cM$, we obtain a polyhedral subdivision of $\ST^s_\circ$ as follows.
We define the open polyhedron
\begin{align} \label{eq:sigma_v-open}
\sigma_v^\circ(\cM) &:= \SetOf{u \in \RR^n}{\init_u(\cM) = \init_v(\cM)} \,\subseteq\, \ST^s_\circ \, ,
\end{align}
which is cut out by the inequalities:
\begin{align}
p^\TT(B) - \sum_{i \in B} u_i &= p^\TT(B') - \sum_{i \in B'} u_i & & \text{for } B, B' \in \supp(\init_v(p)) \, , \label{eq:sigma1} \\
p^\TT(B) - \sum_{i \in B} u_i &> p^\TT(B'') - \sum_{i \in B''} u_i & & \text{for } B \in \supp(\init_v(p)) \, , \, B'' \notin \supp(\init_v(p)) \, . \label{eq:sigma2}
\end{align}
Its closure in $\ST^s_\circ$ with the Euclidean topology is the closed polyhedron
\begin{align} \label{eq:sigma_v}
    \sigma_v(\cM) &= \SetOf{u \in \RR^n}{\supp(\init_v(p)) \subseteq \supp(\init_u(p))} \,\subseteq\, \ST^s_\circ \, ,
\end{align}
i.e., the set of $u \in \RR^n$ such that every basis of $\init_v(\cM)$ is a basis of $\init_u(\cM)$.
Its defining inequalities are \eqref{eq:sigma1} and \eqref{eq:sigma2} but where the latter is relaxed to a non-strict inequality.
It follows from the definition that $\sigma_v(\cM) = \sigma_u(\cM)$ for any $u$ in the relative interior of $\sigma_v(\cM)$.
The \emph{initial complex} $\Sigma^s(\cM)$ is the polyhedral subdivision of $\ST^s_\circ$ composed of all such $\sigma_v(\cM)$. 

\begin{remark}
The initial complex $\Sigma^s(\cM)$ can alternatively be described using the normal fan of a lifted matroid polytope. Writing $e_B := \sum_{i\in B}e_i \in \RR^n$, consider the polytope
\[
    \widehat P(p) := \operatorname{conv} \SetOf{(e_B,p^\TT(B))}{B\in\supp(p)} \subseteq \RR^{n+1},
\]
obtained by lifting each vertex $e_B$ of the underlying matroid base polytope to height $p^\TT(B)$. For each $v\in\RR^n$, the face $F_v$ of $\widehat P(p)$ on which the linear functional $(-v,1)$ is maximized has vertices indexed precisely by the bases of $\init_v(\cM)$, since
\[
    \bigl\langle (-v,1),(e_B,p^\TT(B))\bigr\rangle = p^\TT(B)-\sum_{i\in B}v_i.
\]
Thus, under the identification $u\mapsto(-u,1)$, the initial complex $\Sigma^s(\cM)$ is obtained by intersecting the (outer) normal fan of $\widehat P(p)$ with the affine hyperplane $x_{n+1}=1$.
\end{remark}

We now show that the open $s$-positive part $\cL_\circ^s(\cM)$ of a real tropical linear space is a subcomplex of $\Sigma^s(\cM)$, which provides a polyhedral complex structure on it.
Our description in terms of orientation data of initial matroids unifies the description of ordinary tropical linear spaces as the set of points where the initial matroid is loopless \cite[Proposition~2.3]{SpeyerTLS} with the results for $s$-positive Bergman fans of oriented matroids by \cite{ArdilaKlivansWilliams, Jurgens:2018} described above in \cref{thm:signed+bergman+fan}.

\begin{theorem} \label{thm:linear+space+s-acyclic}
    Let $\cL(\cM) \subseteq \ST^n$ be a real tropical linear space and $s \in \{\splus, \sminus\}^n$.
    Then the $s$-positive part $\cL_\circ^s(\cM)$ is the polyhedral subcomplex of $\Sigma^s(\cM)$ given by
    \[
    \cL_\circ^s(\cM) = \SetOf{v \in \ST^s_\circ}{\init^\SS_v(\cM) \text{ is $s$-acyclic}} \, .
    \]
\end{theorem}
\begin{proof}
    Specializing \cite[Theorem D (iii)]{Smith24} to $\ST$, we obtain that $v \in \cL^s_\circ$ if and only if $s$ is a covector of $\init^\SS_v(\cM)$.
    Recall that $s$ is a covector of $\init^\SS_v(\cM)$ if for all circuits $C \in \cC(\init^\SS_v(\cM))$ we have $0 \in \boxplus_{i=1}^n s_i \ttimes C_i$, or equivalently,
    \[
    \begin{aligned}
        \text{ there exists } &i,j \in [n] \text{ such that } s_i \ttimes C_i = -s_j \ttimes C_j \neq 0\\
        &\textbf{ or } \quad s_i \ttimes C_i = 0  \text{ for all } i \in [n] \, .
    \end{aligned} 
    \]
    The latter case cannot occur: $s \in \{\splus,\sminus\}^n$ would imply that $C = \bm 0$, contradicting that $C$ is a circuit.
    Hence the former case holds for all circuits of $\init_v^\SS(\cM)$, and this is equivalent to $\init_v^\SS(\cM)$ being $s$-acyclic.
    This gives the set description of $\cL^s_\circ$.

    Recall that $\Sigma^s(\cM)$ is a polyhedral complex.
    The set description shows that $\cL^s_\circ$ is a union of open cells $\sigma_v^\circ$ of this complex.
    To see that $\cL^s_\circ$ is also a polyhedral complex, it suffices to show that the closure $\sigma_v$ of each cell is also contained in $\cL^s_\circ$.
    By \eqref{eq:sigma_v}, each $u \in \sigma_v$ has the property that each circuit of $\init^\SS_u(\cM)$ contains a circuit of $\init^\SS_v(\cM)$.
    It follows that if $\init^\SS_v(\cM)$ is $s$-acyclic then $\init^\SS_u(\cM)$ is also $s$-acyclic, hence $u \in \cL^s_\circ$.
\end{proof}

We now consider the general case where $s\in \SS^n$ with $Z := Z(s) \neq \emptyset$, and $\ST^s_\circ \cong \RR^{N(s)}$.
The previous definition of the initial complex does not immediately transfer, as the initial matroid $\init_v(\cM)$ is only well-defined when all the coordinates of $v$ are finite.
We avoid this by contracting the infinite coordinates $Z$ from $\cM$.
In general, for any $s\in \SS^n$ we define the initial complex to be
\begin{align} \label{eq:initial+complex+strata}
\Sigma^s(\cM) := \Sigma^{s \setminus Z}(\cM/Z) \times \{-\infty\}^{Z} \, ,    
\end{align}
where $\Sigma^{s \setminus Z}(\cM/Z)$ is viewed as a polyhedral decomposition of $\RR^{N(s)}$.
Observe that this agrees with the previous definition of the initial complex when $s \in \{\splus,\sminus\}^n$.
Moreover, this gives a polyhedral decomposition of each of the strata of $\ST^n$.

\begin{corollary} \label{cor:linear+space+s-acyclic}
    Let $\cL(\cM) \subseteq \ST^n$ be a real tropical linear space and $s \in \SS^n$.
    Denote $Z := Z(s)$ and $\tilde{s} := s \setminus Z \in \{\splus,\sminus\}^{N(s)}$.
    Then the $s$-positive part $\cL_\circ^s(\cM)$ is the polyhedral subcomplex of $\Sigma^s(\cM)$ given by
    \begin{align*}
    \cL_\circ^s(\cM) &= \SetOf{v \in \ST^{\tilde s}_\circ}{\init^\SS_v(\cM/Z) \text{ is ${\tilde s}$-acyclic}} \times \{-\infty\}^{Z} \, .
    \end{align*}
\end{corollary}
\begin{proof}
    By \cref{prop:minors}, we can write $\cL_\circ^s(\cM)$ as
    \begin{equation}\label{eq:linear+space+contraction}
        \cL_\circ^s(\cM) = \cL_\circ^{\tilde{s}}(\cM/Z) \times \{-\infty\}^{Z} \,\subseteq\, \ST_\circ^{\tilde{s}} \times \{-\infty\}^{Z} = \ST_\circ^s \, .
    \end{equation}
    By \cref{thm:linear+space+s-acyclic}, $\cL_\circ^{\tilde{s}}(\cM/Z)$ is the polyhedral subcomplex of $\Sigma^{\tilde{s}}(\cM/Z)$
    \begin{align} \label{eq:initial+structure+contraction}
    \cL_\circ^{\tilde{s}}(\cM/Z) = \SetOf{v \in \ST^{\tilde s}_\circ}{\init^\SS_v(\cM/Z) \text{ is ${\tilde s}$-acyclic}} \,.
    \end{align}
    Combining \eqref{eq:linear+space+contraction} and \eqref{eq:initial+structure+contraction} gives the result on the level of sets.
    The claim that this is a polyhedral complex follows from \eqref{eq:initial+complex+strata}.
\end{proof}

\begin{remark}
The $s$-positive part $\cL_\circ^s(\cM)$ of a real tropical linear space can also be understood in terms of the corresponding matroid polytope subdivision. 
Let $\mathcal D$ be the regular subdivision of the base polytope of the underlying matroid of $\cM/Z$ induced by the valuated matroid $(\cM/Z)^\TT$, obtained by projecting the upper faces of the lifted matroid polytope back to $\RR^{N(s)}$.
Each cell of $\mathcal D$ has an associated oriented initial matroid $\init^{\SS}_v(\cM/Z)$.
By \cref{cor:linear+space+s-acyclic}, the cells of $\cL_\circ^s(\cM)$ are dual precisely to the cells of $\mathcal D$ whose associated oriented matroids are $\tilde s$-acyclic.
This correspondence reverses inclusions: larger cells of $\mathcal D$ correspond to smaller cells of the initial complex.
Since $\cL_\circ^s(\cM)$ is a subcomplex of the initial complex, every cell of $\mathcal D$ containing an $\tilde s$-acyclic cell is again $\tilde s$-acyclic. However, faces of $\tilde s$-acyclic cells need not themselves be $\tilde s$-acyclic, so these cells need not form a subcomplex of $\mathcal D$.
\end{remark}

\begin{example}\label{ex:polytope+duality}
 Consider the rank-$2$ real tropical linear space discussed in \cref{ex:linear+space}, with Pl\"ucker vector 
\[
    p=\bigl((+1,0),(-1,0),(+1,0),(+1,0),(-1,0),(+1,-1)\bigr).
\]
Its underlying matroid is the uniform matroid $U_{2,4}$, whose base polytope is the octahedron $\Delta(2,4)$. The regular subdivision $\cD$ induced by $p^\TT$, using the upper convex hull, consists of two square pyramids with apices $e_{12}$ and $e_{34}$ joined by the common square $Q=\operatorname{conv}\{e_{13},e_{14},e_{23},e_{24}\}$.
 For the sign vector $s=(\splus,\sminus,\sminus,\splus)$, the inclusion-minimal $s$-acyclic cells of $\cD$ are precisely the inner square $Q$ and the two outer triangles $T_2=\operatorname{conv}\{e_{12},e_{23},e_{24}\}$, $T_3=\operatorname{conv}\{e_{13},e_{23},e_{34}\}$.

    \begin{figure}[ht]
        \centering
        \includegraphics[scale=0.8]{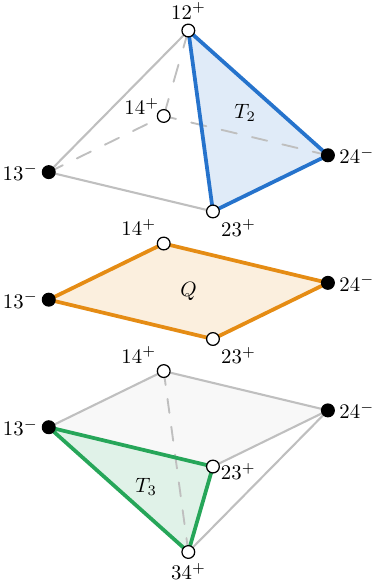}
        \caption{For $s=(\splus,\sminus,\sminus,\splus)$, the faces of the $s$-positive part of the real tropical linear space in \cref{fig:realtls} are dual to the $s$-acyclic faces of the corresponding matroid subdivision.}
        \label{fig:s_acyclic_subdivision}
    \end{figure}
 \cref{fig:s_acyclic_subdivision} depicts the matroid subdivision $\cD$, with each vertex $e_{ij}$ labeled and colored according to the sign of the original Pl\"ucker coordinate $p(ij)$. The three minimal $s$-acyclic cells are highlighted in the figure. Both square pyramids are also $s$-acyclic, and these five cells are the only $s$-acyclic cells of the subdivision. Dually, after quotienting by the common lineality space $\RR(1,1,1,1)$, the open $s$-positive part $\cL_\circ^s(\cM)$ is a path consisting of a bounded edge dual to $Q$ and two unbounded rays dual to $T_2$ and $T_3$, with its two vertices dual to the two square pyramids. 
 This agrees with the picture shown in \cref{fig:realtls}, where the part of $\cL$ contained in the open orthant $\ST^{(\splus,\sminus,\sminus,\splus)}$ is the lower left part of the picture between the points $H_2$ and $H_3$, with segment colors matching those of their dual faces.
\end{example}

\subsection{Local structure} \label{sec:local+behaviour}

In this section, we describe the local behavior of real tropical linear spaces and their $s$-positive parts in terms of $s$-positive Bergman fans.

Given an oriented matroid $\cM$ and $w \in \RR^n$, recall the definition of $\cM_w$ from \eqref{eq:Mw}.
A keen reader may note that the construction of $\cM_w$ is very similar to that of initial matroids: we make this connection precise as follows.
There is a canonical valuation one can place on an oriented matroid $\cM$:
we define $\widehat{\cM}$ to be the oriented valuated matroid with circuits 
\[
\cC(\widehat{\cM}) = \SetOf{\widehat{C} \in \ST^n}{C \in \cC(\cM)} \, , \quad \text{ where } \quad \widehat{C}_i = \begin{cases}
    (C_i, 0) & \text{if } C_i \neq 0, \\ -\infty & \text{if } C_i = 0. 
\end{cases}
\]
From the circuit definition of initial matroids, it is straightforward to verify that $\cM_w$ is equal to the initial matroid $\init^\SS_w(\widehat{\cM})$ of $\widehat{\cM}$, in which we remember only the signs.
Combining \cref{thm:signed+bergman+fan} and \cref{thm:linear+space+s-acyclic}, we immediately obtain that the $s$-positive Bergman fan is a special case of the $s$-positive part of a real tropical linear space.
\begin{corollary} \label{cor:s+positive+bergman+is+real+tropical}
    Let $\cM$ be an oriented matroid and $s \in \{\splus,\sminus\}^n$.
    Then, under the identification of ambient spaces $\ST^s_\circ \cong \RR^n$, we have $$\cL_\circ^s(\widehat{\cM}) = \cB^s(\cM).$$
\end{corollary}

\begin{remark}
    \cref{cor:s+positive+bergman+is+real+tropical} implies that $\cB^s(\cM)$ inherits a polyhedral complex structure in terms of initial matroids.
    One may define its open and closed cells analogously to \eqref{eq:sigma_v-open} and \eqref{eq:sigma_v}.
    This polyhedral complex structure is sometimes called the {\it coarse} polyhedral complex structure on $\cB^s(\cM)$.
    In contrast, the flag structure given in \cref{def:signed+bergman+fan} is often called the {\it fine} polyhedral complex structure, as it refines the coarse complex structure.
    This is unique to the trivial valuation context: in general, real tropical linear spaces do not have a fine structure analogous to this.
\end{remark}

We next show that $s$-positive Bergman fans play a more fundamental role than simply being trivially valued real tropical linear spaces: locally, every real tropical linear space looks like an $s$-positive Bergman fan.

\begin{definition}\label{def:star}
    Let $\Sigma$ be a polyhedral complex in $\RR^n$ and $v$ a point in $\Sigma$.
    The \emph{star} of $\Sigma$ at $v$ is the polyhedral fan 
    \[
    \Starr_v(\Sigma) =  \SetOf{u \in \RR^n}{v+\varepsilon u \in \Sigma \text{ for all sufficiently small } \varepsilon>0}\,.
    \]
\end{definition}
The star $\Starr_v(\Sigma)$ records what $\Sigma$ locally looks like around the point $v$.
In particular, there exists some open ball $B_{v,\varepsilon}$ centered at $v$ with radius $\varepsilon$ such that
\begin{equation}\label{eq:star+local}
\Sigma \cap B_{v,\varepsilon} = (v + \Starr_v(\Sigma)) \cap B_{v,\varepsilon} \, .    
\end{equation}

\begin{proposition} \label{prop:star}
    Let $\cM$ be an oriented valuated matroid and $s \in \{\splus,\sminus\}^n$.
    For any point $v \in \cL_\circ^s(\cM)$ 
    \[
    \Starr_v(\cL_\circ^s(\cM)) = \cB^s(\init^\SS_v(\cM)) \, .
    \]
\end{proposition}
\begin{proof}
    From the definitions, it is straightforward to check that $(\init^\SS_v(\cM))_u = \init^\SS_{v+\varepsilon u}(\cM)$ for all sufficiently small $\varepsilon > 0$ (see \cite[Lemma 3.1.3]{Molina:2025} for an explicit proof).
    This, coupled with \cref{thm:signed+bergman+fan} and \cref{thm:linear+space+s-acyclic}, gives
    \begin{align*}
        \cB^s(\init^\SS_v(\cM)) &= \SetOf{u \in \RR^n}{(\init^\SS_v(\cM))_u \text{ is $s$-acyclic}}\\
        &= \SetOf{u \in \RR^n}{\init^\SS_{v+\varepsilon u}(\cM) \text{ is $s$-acyclic for all sufficiently small } \varepsilon>0}\\
        &= \SetOf{u \in \RR^n}{v+\varepsilon u \in \cL_\circ^s(\cM) \text{ for all sufficiently small } \varepsilon>0}\\
        &= \Starr_v(\cL_\circ^s(\cM)) \, . \qedhere
    \end{align*}
\end{proof}

\cref{prop:star} allows us to deduce our first formal statement on the dimension of $\cL_\circ^s(\cM)$.

\begin{corollary}\label{cor:dimension}
    Let $\cM$ be a rank-$d$ oriented valuated matroid and $s \in \cV^*(\cM^\SS)$.
    Then $\cL^s_\circ(\cM)$ is a pure polyhedral complex of dimension $d - \rk(Z(s))$.
\end{corollary}
\begin{proof}
    We first note that if $\cN$ is an oriented valuated matroid then $\init^\SS_v(\cN)$ is an oriented matroid of the same rank, for any $v \in \RR^n$. 
    This holds as each basis of the underlying matroid $\underline{\init^\SS_v(\cN)}$ is a basis of the underlying matroid $\underline{\cN}$.

    We first consider the case where $s \in \{\splus,\sminus\}^n$.
    By \cref{prop:star}, for every point $v \in \cL_\circ^s(\cM)$ we have $\Starr_v(\cL_\circ^s(\cM)) = \cB^s(\init^\SS_v(\cM))$.
    Recall from \cref{def:signed+bergman+fan} that $\cB^s(\init^\SS_v(\cM))$ is a pure polyhedral fan of dimension $\rk(\init^\SS_v(\cM)) = \rk(\cM) = d$.
    As this holds for all points in $\cL^s_\circ(\cM)$, it must be pure and of dimension $d$.

    Now suppose $s \in \SS^n$.
    Let $Z := Z(s)$ and $\tilde{s}:= s \setminus Z \in \{\splus,\sminus\}^{N(s)}$.
    As in \eqref{eq:linear+space+contraction}, we have $\cL^s_\circ(\cM) = \cL^{\tilde{s}}_\circ(\cM/Z) \times \{-\infty\}^Z$.
    The previous case now gives us that $\cL^{\tilde{s}}_\circ(\cM/Z)$ is pure of dimension $\rk(\cM/Z) = d - \rk(Z)$, hence so is $\cL^s_\circ(\cM)$.
\end{proof}

\begin{example}\label{ex:s-positive-bergman}
Consider the rank-2 real tropical linear space $\cL(\cM)$ from \cref{ex:linear+space}, and the point
\[
v = \bigl((+1,0),(-1,0),(-1,0),(+1,0)\bigr) \in \cL \, , 
\]
which was labeled $D$ in \cref{fig:realtls}.
This is a vertex of the open $s$-positive part $\cL^s_\circ(\cM)$, where $s=(\splus,\sminus,\sminus,\splus)$.
Recall from \cref{ex:polytope+duality} that $\cL^s_\circ(\cM)$ is dual to the $s$-acyclic faces of the matroid subdivision $\cD$ in \cref{fig:s_acyclic_subdivision}.
In particular, $v$ is dual to the upper square pyramid $P = \conv(e_{12},e_{13},e_{14},e_{23},e_{24})$.
The (oriented) initial matroid $\init^\SS_v(\cM)$ has oriented Pl\"ucker vector $\init^\SS_v(p)=(+1,-1,+1,+1,-1,0)$, whose support and signs match the vertices and attached signs of $P$.

We use \cref{prop:star} to describe $\cL^s_\circ(\cM)$ locally around the point $v$.
One can check that there are exactly two maximal $s$-flags of covectors of $\init^\SS_v(\cM)$, namely
\[
\begin{array}{cccccc}
& (0,0,0,0) & \prec & (+1,0,-1,+1) & \prec & (+1,-1,-1,+1) \, ,\\
\text{ and } & (0,0,0,0) & \prec & (+1,-1,0,0) & \prec & (+1,-1,-1,+1) \, .
\end{array}
\]
It follows from \cref{def:signed+bergman+fan} that 
$$\cB^s(\init^\SS_v(\cM)) = (\Cone(e_{134}) \cup \Cone(e_{12})) + \RR\cdot(1,1,1,1).$$
By \cref{prop:star}, this agrees with the star $\Starr_v(\cL_\circ^s(\cM))$, which captures the local behavior of $\cL_\circ^s(\cM)$ around $v$. 
Indeed, as we can see in \cref{fig:realtls},
the two-dimensional cone $\Cone(e_{134}) + \RR\bm{1}$ corresponds to the blue ray that allows the second coordinate to decrease arbitrarily.
The other two-dimensional cone $\Cone(e_{12}) + \RR\bm{1}$ corresponds to the orange line segment along which the first and second coordinates increase.
Note that $\cB^s(\init^\SS_v(\cM))$ does not agree with $\cL_\circ^s(\cM)$ globally: the two differ from the point labeled $E$ onwards, where $\cL_\circ^s(\cM)$ follows the new green cell that $\cB^s(\init^\SS_v(\cM))$ does not detect.
\end{example}

\subsection{Tropical convexity}

A key property of linear subspaces of $\RR^n$ is that they are convex.
This property is maintained for tropical linear spaces under a natural extension of convexity to the tropical hyperfield.
Loho and Skomra \cite{LohoSkomra24} showed that the same paradigm holds for real tropical linear spaces, though the definition of convexity is more subtle in this case.

We first recall the definition of tropical convexity.
This is more naturally described via the semifield structure on $\TT$, whose addition operation is
\[
a \tplus b = \max(a,b) \, .
\]
\begin{definition} \label{def:tconv}
    A set $K \subseteq \TT^n$ is \emph{tropically convex} if for all $x,y \in K$ and $\lambda, \mu \in \TT$ with $\max(\lambda,\mu) = 0$ we have
    \[
    \lambda \ttimes x \tplus \mu \ttimes y \in K.
    \]
    Given a set $S \subseteq \TT^n$, its \emph{tropical convex hull} $\tconv(S)$ is the smallest tropically convex set containing $S$.
\end{definition}
The intersection of tropically convex sets is tropically convex.
This ensures $\tconv(S)$ is well-defined: there is a unique smallest tropically convex set containing $S$.

\begin{remark} \label{rem:composition}
    The operators $\circ, \tplus$ and $\lsum$ can all be unified in the following way.
    Let $*_\HH$ be the binary operator over any hyperfield $\HH$ that restricts the hyperaddition to a single-valued operation, defined as
    \[
    a *_\HH b = \begin{cases}
        a \boxplus_\HH b & \text{if } |a \boxplus_\HH b| = 1 \, , \\
        a & \text{if } |a \boxplus_\HH b| > 1 \, .
    \end{cases}
    \]
    It is straightforward to verify that $\circ = *_\SS$, $\tplus = *_\TT$, and $\lsum = *_{\ST}$.
    All of these operators were used as composition operators for the defining covector axiom systems over these hyperfields; see \cite{BowlerPendavingh26}.
\end{remark}

Signed tropical convexity is more subtle: it is not sufficient to simply take `convex combinations'.
We need an additional condition to ensure that when moving between neighboring orthants, we include the point at their common boundary.

We will denote the sets of `positive' and `non-negative' signed tropical numbers by 
$$\ST_{> 0} := \{\lambda \in \ST \colon \lambda^\SS = +1\}  \qquad \text{ and } \qquad \ST_{\geq 0} := \ST_{>0} \cup \{-\infty\}.$$ 

\begin{definition}[\cite{LohoSkomra24}] 
\label{def:convex}
    A set $K \subseteq \ST^n$ is \emph{signed-tropically convex} if:
    \begin{enumerate}
        \item \label{eq:left+sum} for any $x,y \in K$ and $\lambda, \mu \in \ST_{\geq 0}$ with $\lambda \boxplus \mu = (\splus,0)$, we have
        \[
        \lambda \ttimes x \lsum \mu \ttimes y \in K;
        \]
        \item \label{eq:cancellation} if $(u,v,w), (u, -v, w) \in \ST^k \times \ST \times \ST^{n-k-1}$ for $0 \leq k \leq n-1$ are contained in $K$, then
        \[
        (u, -\infty, w) \in K \, .
        \]
    \end{enumerate}
Given a set $S \subseteq \ST^n$, its \emph{signed tropical convex hull} $\stconv(S)$ is the smallest signed-tropically convex set containing $S$.
\end{definition}
As with tropical convexity, an intersection of signed-tropically convex sets is signed-tropically convex \cite[Corollary 3.5]{LohoSkomra24}, hence the signed tropical convex hull $\stconv(S)$ is well-defined.

\begin{remark}
Loho and Skomra introduced two different notions of convexity in $\ST^n$: tropical closed convexity and tropical open convexity.
A subset of $\ST^n$ is tropically closed (resp. open) convex if and only if it can be written as the intersection of closed (resp. open) tropical halfspaces.
Our definition of signed tropical convexity corresponds to closed tropical convexity: the formulation given in \Cref{def:convex} is derived in \cite[Proposition 3.14]{LohoSkomra24}.
\end{remark}

Many properties that hold for tropically convex sets in $\TT^n$ do not hold for signed-tropically convex sets in $\ST^n$.
For example, signed-tropically convex sets need not even be connected: see \cite[Example 3.13]{LohoSkomra24}.
However, when restricting to strata of $\ST^n$, signed-tropically convex sets behave as usual tropically convex sets do, as we now explain.

Recall, for $s_i \in \{+1,-1\}$, the identification
\[
\ST^{s_i} = \{x \in \ST \colon x^\SS = s_i \} \cup \{-\infty\} \cong \TT
\]
given by $x \mapsto x^\TT$, where we simply forget the sign.
This extends to the identification $\ST^s \cong \TT^{N(s)}$ from \eqref{eq:charts}.
We say a set $K \subseteq \ST^s$ is tropically convex if it is tropically convex under this identification $\ST^s \cong \TT^{N(s)}$.
The following lemma shows that signed tropical convexity and tropical convexity are equivalent in any stratum $\ST^s$.

\begin{lemma} \label{lem:signed=tropical+convexity}
    Let $s \in \SS^n$ and $K \subseteq \ST^s$.
    Then $K$ is signed-tropically convex if and only if it is tropically convex.
\end{lemma}
\begin{proof}
    Let $x, y \in K \subseteq \ST^s$ and $\lambda, \mu \in \ST_{\geq 0}$ such that $\lambda \boxplus \mu = (+1,0)$, and let $z = \lambda \ttimes x \lsum \mu \ttimes y$.
    We first show that $z \in \ST^s$.
    As $\ttimes$ and $\lsum$ are defined coordinate-wise, it suffices to show that $z^\SS_i \in \{s_i, 0\}$ for all $i$.
    Since $x, y \in \ST^s$, we have $x_i^\SS, y_i^\SS \in \{s_i,0\}$.
    As $\lambda^\SS, \mu^\SS \neq -1$, it follows that both $(\lambda \ttimes x_i)^\SS, (\mu \ttimes y_i)^\SS \in \{s_i,0\}$.
    This implies $\lambda \ttimes x_i \boxplus \mu \ttimes y_i$ is a singleton rather than a set.
    It then follows from the definition of $\lsum$ and \cref{rem:composition} that
    \begin{align} \label{eq:z=x+y}
    z_i = \lambda \ttimes x_i \boxplus \mu \ttimes y_i \; \Longrightarrow \; z_i \in \{\lambda \ttimes x_i, \mu \ttimes y_i\}.
    \end{align}
    It follows that $z_i^\SS \in \{s_i,0\}$, and hence $z \in \ST^s$.
        
    We next consider $z_i^\TT$.
    From \eqref{eq:z=x+y}, it follows that $z_i^\TT \in \{\lambda^\TT \ttimes x_i^\TT, \mu^\TT \ttimes y_i^\TT\}$.
    By the definition of $\boxplus$, it is necessarily equal to the maximal value, hence
    \[
    z_i^\TT = \lambda^\TT \ttimes x_i^\TT \oplus \mu^\TT \ttimes y_i^\TT \, .
    \]
    It now follows that $z \in K$ for all choices of $x, y \in K$ and $\lambda, \mu \in \ST_{\geq 0}$ (\cref{def:convex}\eqref{eq:left+sum}) if and only if $K$ is tropically convex.
    Furthermore, \cref{def:convex}\eqref{eq:cancellation} is vacuous when all points are contained in $\ST^s$, hence this is equivalent to $K$ being signed-tropical convex.
\end{proof}

\begin{corollary} \label{cor:intersection-convex}
    Let $K \subseteq \ST^n$ be a signed-tropically convex set.
    Then $K \cap \ST^s$ is a tropically convex set.
\end{corollary}
    
\begin{proof}
We deduce this from known properties of (signed) tropically convex sets.
It is clear that $\TT^{N(s)}$ is tropically convex, hence it follows from \cref{lem:signed=tropical+convexity} that $\ST^s$ is signed-tropically convex.
The intersection of signed-tropically convex sets is signed-tropically convex \cite[Corollary 3.5]{LohoSkomra24}, and so $K \cap \ST^s$ is signed-tropically convex.
The result now follows from \cref{lem:signed=tropical+convexity}.
\end{proof}

Tropically convex sets in $\RR^n$ have very simple topology. 
The following is an adaptation of \cite[Proposition 5.22]{Joswig21} from $\RR^n/\RR 1$ to $\TT^n$.

\begin{lemma} \label{lem:contracible}
    Let $K \subseteq \TT^n$ be a non-empty tropically convex set.
    Then $K$ is contractible.
\end{lemma}

\begin{proof}
    Consider $\log \colon \RR_{\geq 0} \to \TT$, where $\log(0) = - \infty$ and $\log(1) = 0$.
    Given some $p \in \TT^n$, consider the map
    \begin{align}
        \eta_p \colon [0,1] \times \TT^n &\longrightarrow \TT^n \nonumber\\
        (t,q) &\longmapsto \begin{cases}
            \log(2t) \ttimes p \tplus q & \text{if } 0 \leq t \leq \frac{1}{2},\\
            p \tplus \log(2(1-t)) \ttimes q & \text{if } \frac{1}{2} \leq t \leq 1.
        \end{cases} \label{eq:homotopy}
    \end{align}
    As sum, max, and $\log$ are all continuous functions, it follows that each coordinate of $\eta_p$ is a composition of continuous functions and hence continuous.
    Furthermore, we note $\eta_p(0,q) = q$ and $\eta_p(1,q) = p$ for all $q \in \TT^n$.

    Now fix $p \in K$.
    By tropical convexity, we have $\eta_p(t,q) \in K$ for any $q \in K$ and $0\leq t \leq 1$.
    As such, $\eta_p$ induces a homotopy equivalence between $K$ and $\{p\}$, hence $K$ is contractible.
\end{proof}

We now turn our focus back to real tropical linear spaces.
These are not just signed-tropically convex; they are signed tropical cones.

\begin{definition}
    A set $K \subseteq \TT^n$ is a \emph{tropical (convex) cone} if it is tropically convex and for all $x \in K$ and $\lambda \in \TT$ we have $\lambda \ttimes x \in K$.
    Given a set $S \subseteq \TT^n$, its \emph{tropical conic hull} $\tcone(S)$ is the smallest tropical cone containing $S$.
    
    A set $K \subseteq \ST^n$ is a \emph{signed tropical (convex) cone} if it is signed-tropically convex and for all $x \in K$ and $\lambda \in \ST_{\geq 0}$ we have $\lambda \ttimes x \in K$.
    Given a set $S \subseteq \ST^n$, its \emph{signed tropical conic hull} $\stcone(S)$ is the smallest signed tropical cone containing $S$.
\end{definition}
Note that both tropical cones and signed tropical cones must contain the tropical origin $\bm{-\infty}$.
We adopt the natural convention that the (signed) tropical conic hull of the empty set is $\{\bm{-\infty}\}$. 

\begin{theorem}[{\cite[Theorem 7.8]{LohoSkomra24}}] \label{thm:linear+space+convex}
Real tropical linear spaces are signed tropical cones.
Moreover, if $\cM$ is an oriented valuated matroid with cocircuits $\cC^*(\cM)$,
then
\[
\cL(\cM) = \stcone(\cC^*(\cM)) \, .
\]
\end{theorem}

We will focus on the topology of $\cL \subseteq \ST^n$ and its $s$-positive parts in \cref{sec:topology}.
However, we can already apply our convexity results to deduce the homotopy type of $\cL^s \subseteq \ST^s$.
As with convex sets, an adaptation of \cref{lem:signed=tropical+convexity} shows that signed tropical cones in $\ST^s$ are equivalent to tropical cones, under the identification $\TT^{N(s)} \cong \ST^s$.

\begin{lemma} \label{lem:signed=tropical+conic}
    Let $s \in \SS^n$ and $K \subseteq \ST^s$.
    Then $K$ is a signed tropical (convex) cone if and only if it is a tropical (convex) cone.
    Moreover, for $S \subseteq \ST^s$, we have 
    \[
    \stcone(S) = \tcone(S).
    \]
\end{lemma}
\begin{proof}
    \cref{lem:signed=tropical+convexity} gives that $K$ is tropically convex if and only if it is signed-tropically convex.
    For any $x \in K \subseteq \ST^s$ and $\lambda \in \ST_{\geq 0}$, we have $(\lambda \ttimes x)^\SS \preceq x^\SS$ hence $\lambda \ttimes x \in \ST^s$.
    It follows that $\lambda \ttimes x \in K$ if and only if $\lambda^\TT \ttimes x^\TT \in K^\TT$, which equals $K$ under the identification $\TT^{N(s)} \cong \ST^s$.
    Hence $K$ is a signed tropical cone if and only if it is a tropical cone.
    The second claim follows immediately from the fact that the smallest signed tropical cone containing $S$ must also be the smallest tropical cone.
\end{proof}

\begin{corollary}\label{cor:L^s-contractible}
    Let $\cL \subseteq \ST^n$ be a real tropical linear space and $s \in \SS^n$.
    Then the $s$-positive part $\cL^s$ is a (signed) tropical convex cone, thus, in particular, contractible.
\end{corollary}
\begin{proof}
    \cref{thm:linear+space+convex} and \cref{cor:intersection-convex} imply that $\cL^s = \cL \cap \ST^s$ is signed-tropically convex, and hence tropically convex by \cref{lem:signed=tropical+convexity}.
    Contractibility follows from \cref{lem:contracible}.
    
    Recall from \ref{covector_1} that for $x \in \cL^s$ and $\lambda \in \ST$, we have $\lambda \ttimes x \in \cL$.
    If $\lambda \in \ST_{\geq 0}$, it follows that $(\lambda \ttimes x)^\SS \preceq x^\SS$, and hence $\lambda \ttimes x \in \cL^s$.
    This proves $\cL^s$ is a signed tropical convex cone: that it is also a tropical cone follows from \cref{lem:signed=tropical+conic}.
\end{proof}

While not strictly required for our later results, we give an explicit convex description of $\cL^s$ and its minimal generators.
Namely, $\cL^s$ is the (signed) tropical conic hull of the cocircuits contained in $\ST^s$.

\begin{theorem}\label{thm:positiveisconvex}
    Let $\cM$ be an oriented valuated matroid with cocircuits $\cC^*(\cM)$, and $s\in \SS^n$.
    Then 
\[
\cL^s(\cM) = \tcone\left(\cC^*(\cM) \cap \ST^s\right) \, .
\]
Moreover, $\cL^s(\cM)$ is minimally generated by any subset $\cD \subset \cC^*(\cM) \cap \ST^s$ such that for each $x \in \cC^*(\cM) \cap \ST^s$, there is a unique $y \in \cD$ and $\lambda \in \ST_{>0}$ such that $x = \lambda \ttimes y$.
\end{theorem}

\begin{proof}
    Recall from \cref{lem:signed=tropical+conic} that tropical cones and conic hulls are equivalent to signed tropical cones and conic hulls in $\ST^s$.
    As such, we will work with the signed notions throughout the proof for easier comparison with the covectors axioms over $\ST$.
    
    \cref{cor:L^s-contractible} gives that $\cL^s$ is a signed tropical cone.
    Let $\cC^s = \cC^*(\cM) \cap \ST^s$; as $\cC^s \subset \cL^s$, it follows that $\stcone(\cC^s) \subseteq \cL^s$.
    We claim we also have the reverse inclusion $\cL^s \subseteq \stcone(\cC^s)$.
    
    Let $v \in \cL^s$ viewed inside $\ST^n$; we show that we can write $v$ as the left sum of cocircuits in $\cL^s$.
    If $v$ is a cocircuit, we are done, so assume it is not.
    By \cite[Proposition 3.7.2]{BLSWZ99}, there exists some cocircuit $u \in \cC^*(\cM)$ with $u^\SS \preceq v^\SS$, hence $u \in \cC^s \subset \cL^s$ as well.
    Furthermore, we can scale $u$ such that $u^\TT \leq v^\TT$ with equality in at least one coordinate.

    Define the \emph{separation set} of $v,w \in \cL$ to be
    \[
    \sep(v,w) = \left\{i \in [n] \; : \; v_i = -w_i \neq -\infty\right\} \, .
    \]
    We claim the following variant of the elimination axiom \ref{covector_3}: 
    \begin{claim}
        Let $v \in \cL^s, w \in \cL$ with $v^\TT \geq w^\TT$ and $\sep(v,w) \neq \emptyset$.
        Then there exists $z \in \cL^s$ and $i \in \sep(v,w)$ such that $z_i = -\infty$ and $z \in v \boxplus w$.
    \end{claim}
        We prove the claim by induction on the cardinality of $\sep(v,w)$.
        If $\sep(v,w) = \{i\}$, then applying \ref{covector_3} implies the existence of $z \in v \boxplus w$ where $z_i = -\infty$.
        As $|\sep(v,w)| = 1$, we have that $v_j \boxplus w_j$ is a singleton for all coordinates $j \neq i$.
        Paired with $v^\TT \geq w^\TT$, this implies that $z_j = v_j$ for all $j \neq i$.
        It follows that $z \in \cL^s$.
        
        Now suppose $|\sep(v,w)| > 1$, and pick some $j \in \sep(v,w)$.
        Applying \ref{covector_3} gives some $z \in v \boxplus w$ with $z_j = -\infty$.
        If $z \in \cL^s$ we are done, so assume that $z \notin \cL^s$.
        We show we can find $x \in \cL^s$ and $y \in \cL$ satisfying $x^\TT \geq y^\TT$, $x\boxplus y \subseteq v\boxplus w$ and $\emptyset \neq \sep(x,y) \subsetneq \sep(v,w)$.
        The claim then follows by induction.

        Let $a = \max(z^\TT_k - v_k^\TT : z_k^\SS = -v^\SS_k \neq 0)$.
        Note that $a$ is the maximum over at least one value as $z \notin \cL^s$ by assumption.
        By a slight abuse of notation, we consider $a$ as both an element of $\RR$ and of $\ST_{> 0}$.
        We define $x = a\ttimes v \lsum z$ and $y = z \lsum a\ttimes v$.
        Observe from the definition of left sum and \cref{rem:composition} that $x_i = \pm y_i$ where the sign differs if and only if $z_i = -a \ttimes v_i$.
        Moreover, by the choice of $a$ there is at least one coordinate with a sign difference, hence $\sep(x,y) \neq \emptyset$.
        Furthermore, we have $j \notin \sep(x,y)$ as $x_j = y_j = a\ttimes v_j \lsum -\infty$.

        We next show $x\boxplus y \subseteq v\boxplus w$.
        Note that as $v^\TT \geq w^\TT$ and $z \in v \boxplus w$, we have
        \[
        z^\TT_i - v^\TT_i \leq \max(v^\TT_i,w^\TT_i) - v^\TT_i = \max(0, w^\TT_i - v^\TT_i) = 0 \, ,
        \]
        hence $a \leq 0$.
        By associativity of hyperaddition on $\ST$, we have
        \[
        x \in a \ttimes v \boxplus z \subseteq a\ttimes v \boxplus (v \boxplus w) = (a\ttimes v \boxplus v) \boxplus w = v \boxplus w \, ,
        \]
        and similarly $y \in v \boxplus w$.
        Hence $x \boxplus y \subseteq v \boxplus w$.

        Finally, we show $\sep(x,y) \subsetneq \sep(v,w)$.
        Suppose $i \notin \sep(v,w)$, then as $z \in v \boxplus w$ where $v^\TT \geq w^\TT$, we have $z^\TT_i = \max(v^\TT_i,w^\TT_i)$ and hence $z_i = v_i$.
        It follows that $y_i = x_i = v_i$, and hence $i \notin \sep(x,y)$.
        This gives the claim that $\sep(x,y) \subseteq \sep(v,w)$: the strictness follows from $j \in \sep(v,w) \setminus \sep(x,y)$.
        This completes the proof of the claim.
    
    Going back to the main proof, applying the claim to $v \in \cL^s$ and $-u \in \cL$, there exists some coordinate $i\in \sep(v,-u)$ and $z \in \cL^s$ with $z \in v \boxplus -u$ and $z_i = -\infty$.
    By reversibility of hyperaddition (i.e., $x \in y \boxplus z \Leftrightarrow z \in x \boxplus (-y)$; see e.g. \cite[Remark 2.3]{BakerBowler}), we deduce that $v \in u \boxplus z$.
    Moreover, as $u^\TT \leq v^\TT$ we can write $v = u \lsum z$.
    As both $u, z \in \cL^s$ have strictly smaller support than $v$, we can iterate this process on $z$ to get an expression of $v$ as the left sum of cocircuits in $\cL^s$. 
    This proves the reverse containment $\cL^s \subseteq \stcone(\cC^s)$.

    For the minimal generation statement, let $x \in \cC^*(\cM) \cap \ST^s$, and let $y,z \in \cL^s$ such that $x = y \lsum z$.
    It follows from the definition of left sum that the supports $\underline{y},\underline{z} \subseteq [n]$ must be contained in $\underline{x}$.
    However, $x$ is a cocircuit, a covector of minimal support, and so $y,z$ must have support equal to $x$ and so are also cocircuits.
    It follows from \cite[Definition 3.8]{BakerBowler} that there exist $\lambda_y, \lambda_z \in \ST_{>0}$ such that $y = \lambda_y \ttimes x$ and $z = \lambda_z \ttimes x$.
    We deduce that a cocircuit $x$ can only be written as the left sum of cocircuits in the positive span of $x$.
    As such, any subset $\cD \subseteq \cC^*(\cM) \cap \ST^s$ that has exactly one representative for each rescaling class of $\cC^*(\cM) \cap \ST^s$ is a minimal generating set for $\cL^s = \stcone(\cD)$.
\end{proof}

\begin{example}
    We return to our running example of the real tropical linear space $\cL(\cM)$ introduced in \cref{ex:linear+space} and depicted in \cref{fig:realtls}.
    Let $s = (+1,-1,-1,+1) \in \SS^4$, and consider the slice $\cL^s(\cM) \cap \{x_4 = (+1,0)\}$.
    There are exactly two cocircuits of $\cM$ contained in this slice, namely $H_2$ and $H_3$.
    Using the identification $\ST^s \cong \TT^4$ by forgetting signs, these have coordinates
    \[
    H_2 = (0, -\infty, 0, 0) \; \text{ and } \; H_3 = (1,1,-\infty, 0) \, .
    \]
    We show explicitly that all other points of $\cL^s(\cM) \cap \{x_4 = (+1,0)\}$ lie in the tropical convex hull of $H_2$ and $H_3$.
    Let $\lambda, \mu \in \TT$ be such that $\max(\lambda, \mu) = 0$. 
    Then from \cref{def:tconv}, the points in the tropical convex hull of $H_2$ and $H_3$ are of the form
    \[
    \lambda \ttimes H_2 \tplus \mu \ttimes H_3 =
    \begin{cases}
        (0,1+\mu,0,0) & \text{if } \lambda = 0 \, , \, \mu \leq -1; \\ 
        (1+\mu,1+\mu,0,0) & \text{if } \lambda = 0 \, , \, -1 \leq \mu \leq 0; \\ 
        (1,1,\lambda,0) & \text{if } \lambda \leq 0 \, , \, \mu = 0. \\ 
    \end{cases}
    \]
    We refer to \cref{fig:realtls} to see how these cases correspond to different faces of $\cL^s(\cM) \cap \{x_4 = (+1,0)\}$.
    The points of the form $(0,1+\mu,0,0)$ arising in the first case form the blue line segment between $H_2$ and $D$.
    The points of the form $(1+\mu,1+\mu,0,0)$ arising in the second case form the orange line segment between $D$ and $E$.
    The points of the form $(1,1,\lambda,0)$ arising in the third case form the green line segment between $E$ and $H_3$.
    Hence $\tconv(H_2, H_3) = \cL^s(\cM) \cap \{x_4 = (+1,0)\}$.
    
    Taking all tropical scalings of $H_2$ and $H_3$ gives us all of the cocircuits in $\ST^s$.
    Removing the restriction on the $x_4$ coordinate, we obtain that $\cL^s(\cM) = \tcone(H_2,H_3)$ is the tropical cone minimally generated by $H_2$ and $H_3$.
    A similar calculation across all orthants where $\cL_\circ^s(\cM) \neq \emptyset$ shows that $\cL^s(\cM)$ is the tropical cone minimally generated by the two unique (up to scaling) cocircuits in that orthant.
\end{example}

\subsection{Real tropical modifications}
In this subsection we explore the recursive structure of real tropical linear spaces induced by deletion and contraction of matroids.

Let $\cM$ be an oriented valuated matroid and $e \in [n]$ an element of its ground set.
Let 
$$\ST^{[n] - e} \cong \SetOf{x \in \ST^n}{x_e = -\infty}$$ 
denote the $e$-th coordinate hyperplane of $\ST^n$.
Recall from \cref{prop:minors} that
\begin{itemize}
    \item $\cL(\cM\backslash e)$ is the coordinate projection of $\cL(\cM)$ onto $\ST^{[n] - e}$,
    \item $\cL(\cM/e)$ is the restriction of $\cL(\cM)$ to $\ST^{[n] - e}$.
\end{itemize}

We now describe the structure of $\cL(\cM)$ by means of the surjective projection map $\cL(\cM) \to \cL(\cM\backslash e)$.
\cref{prop:modification} below is a real version of \emph{tropical modification} \cite{Shaw:2010, Kalinin}, a process in which one lifts a tropical variety in $\TT^{n-1}$ to $\TT^{n}$.
We show how to obtain $\cL(\cM)$ as a lifting of $\cL(\cM\backslash e)$.

Recall that a sum of elements in $\ST$ either results in a singleton or an \emph{interval} of the form
\begin{equation} \label{eq:interval}
[-a,a] = \{b \in \ST \; : \; b^\TT \leq a^\TT\} \, , \quad \text{for } a \in \ST_{\geq 0} \, .
\end{equation}
This interval can only be obtained as the sum $a \boxplus -a$, possibly with other elements $c$ such that $c^\TT \leq a^\TT$, and always contains $-\infty$.
We call $[-\infty,-\infty] = \{-\infty\}$ the trivial interval.
We also consider all of $\ST$ to be an interval, despite not being obtainable as a sum of elements.

To describe the fibers of the projection map $\cL(\cM) \to \cL(\cM\backslash e)$, we introduce the following notation. 
Given an oriented valuated matroid $\cM$ and an element of its ground set $e \in [n]$, we define $\Delta^e_{\cM}$ to be the function that sends $v \in \ST^{[n]-e}$ to the (possibly empty) subset of $\ST$:
\begin{equation} \label{eq:modification-lifting}
\Delta^e_{\cM}(v) := \{\lambda \in \ST \; : \; -\lambda \ttimes C_e \in \bigboxplus_{i \neq e} v_i \ttimes C_i \quad \forall \, C \in \cC(\cM)\} \, .    
\end{equation}
We will drop the subscripts and superscripts $\Delta := \Delta^e_{\cM}$ where they are clear from context.

\begin{proposition} \label{prop:modification}
Let $\cM$ be an oriented valuated matroid and $e \in [n]$ an element of its ground set.
Then
\begin{equation}\label{eq:modification}
\cL(\cM) = \SetOf{(v, \lambda) \in \ST^{[n]-e} \times \ST}{v \in \ST^{[n] - e} \, \text{ and } \, \lambda \in \Delta(v)} \, .
\end{equation}
Moreover,
\begin{itemize}
    \item $\Delta(v)$ is empty if and only if $v \notin \cL(\cM \backslash e)$,
    \item $\Delta(v)$ is a finite singleton if and only if $v \in \cL(\cM \backslash e)$ but $v \notin \cL(\cM/e)$,
    \item $\Delta(v)$ is an interval if and only if $v \in \cL(\cM/e)$.
\end{itemize}
\end{proposition}

\begin{proof}
    The following argument will be entirely over $\ST$; in particular, $-x$ and $x^{-1}$ denote respectively the additive and multiplicative inverse of $x$ in $\ST$.
    
    Fix some $v \in \ST^{[n]-e}$. 
    By definition of $\Delta$ and the reversibility axiom of hyperfields ($x \in y \boxplus z \Longleftrightarrow z \in x \boxplus (-y)$; see e.g. \cite[Remark 2.3]{BakerBowler}), we have 
    \[
    \lambda \in \Delta(v) \quad \Longleftrightarrow \quad
    -\infty \in \lambda \ttimes C_e \boxplus\left(\bigboxplus_{i\neq e} v_i \ttimes C_i\right) \quad \forall C \in \cC(\cM) \quad \Longleftrightarrow \quad (v,\lambda) \in \cL(\cM) \, .
    \]
    As $\cL(\cM \setminus e)$ is the coordinate projection of $\cL$ onto $\ST^{[n]-e}$, it follows that $\Delta(v)$ is non-empty if and only if $v \in \cL(\cM\backslash e)$.
    Furthermore, this proves the equality \eqref{eq:modification}.

    Now, suppose $v \in \cL(\cM\backslash e) \setminus \cL(\cM/e)$.
    As $v$ is the projection of a point in $\cL(\cM)$, there exists some $\lambda \in \Delta(v)$.
    Since $v \notin \cL(\cM/e)$, there exists some circuit $C \in \cC(\cM)$ such that $v \not\perp (C \setminus e)$, i.e., $-\infty \notin \bigboxplus_{i \neq e} v_i \ttimes C_i$.
    As $\ST$ is a stringent hyperfield, it follows that $\gamma =\bigboxplus_{i \neq e} v_i \ttimes C_i$ equals a finite singleton.
    By \eqref{eq:modification-lifting}, we have
    \[
    -\lambda \ttimes C_e \in \bigboxplus_{i \neq e} v_i \ttimes C_i = \gamma \quad \Longrightarrow \quad \lambda = -\gamma \ttimes C_e^{-1} \, ,
    \]
    where $C_e$ is invertible as $\gamma \neq -\infty$.
    Hence $\lambda$ is uniquely determined, and $|\Delta(v)| = 1$.

    Finally, suppose $v \in \cL(\cM/e)$, hence for each $C \in \cC(\cM)$, we have $-\infty \in \bigboxplus_{i \neq e} v_i \ttimes C_i$.
    As $\bigboxplus_{i \neq e} v_i \ttimes C_i$ contains $-\infty$, it equals some (possibly trivial) interval $[-\gamma_C, \gamma_C]$ where $\gamma_C \in \ST_{\geq 0}$, as given in \eqref{eq:interval}.
    For $\lambda \in \Delta(v)$, it follows that 
    \begin{align*}
    -\lambda \ttimes C_e \in [-\gamma_C, \gamma_C] \quad \Longleftrightarrow \quad
    \lambda \in \begin{cases}
        [\gamma_C \ttimes C_e^{-1}, -\gamma_C \ttimes C_e^{-1}] & \text{if } C_e \neq -\infty, \\
        \ST & \text{if } C_e = -\infty.
    \end{cases}
    \end{align*}
    Taking the intersection of these intervals over all $C \in \cC(\cM)$ gives that $\Delta(v)$ is also an interval.
\end{proof}

\begin{remark}
    It is worth mentioning what \cref{prop:modification} says in the case $e$ is either a loop or a coloop.
    If $e$ is a loop, then there exists some circuit $C \in \cC(\cM)$ with $C_e \neq -\infty$ and $C_f = -\infty$ for all $f \neq e$.
    Substituting this into \eqref{eq:modification-lifting}, we obtain $\Delta(v) = \{-\infty\}$ for all $v \in \cL(\cM \setminus e)$.
    From \cref{prop:modification}, it follows that $\cL(\cM/e) = \cL(\cM \setminus e)$ and that $\cL(\cM) = \cL(\cM/e) \times \{-\infty\} \subseteq \ST^{[n]-e} \times \ST$.

    If $e$ is a coloop, then every circuit $C \in \cC(\cM)$ has $C_e = -\infty$.
    Combining with the definition in \eqref{eq:modification-lifting}, we obtain that $\Delta(v) = \ST$ for all $v \in \cL(\cM \setminus e)$.
    From \cref{prop:modification}, it again follows that $\cL(\cM/e) = \cL(\cM \setminus e)$, but now we have that $\cL(\cM) = \cL(\cM/e) \times \ST$.
\end{remark}

\begin{example}
    Recall the real tropical linear space $\cL(\cM)$ introduced in \cref{ex:linear+space} and shown in \cref{fig:realtls}.
    Fix the ground set element $e=1$.
    \cref{prop:minors} gives that $\cL(\cM / e)$ is the restriction of $\cL(\cM)$ to $\{x_1 = -\infty\}$, i.e., all $\ST$-multiples of the point labeled $H_1$. Similarly, $\cL(\cM \setminus e)$ is the projection of $\cL(\cM)$ onto the coordinate hyperplane $\{x_1 = -\infty\}$, depicted in \cref{fig:realtls_projection}.
    \cref{prop:modification} tells us that this projection is one-to-one everywhere outside of $\cL(\cM / e)$, as shown in Figures~\ref{fig:realtls} and~\ref{fig:realtls_projection}.
    In contrast, the line segment from $B$ to $C$ in $\cL(\cM)$ gets collapsed to the point $H_1$ in $\cL(\cM /e)$.
    Using \eqref{eq:modification-lifting}, a direct computation tells us that $\Delta(H_1) = [(-1,0),(+1,0)]$, and $\{H_1\} \times \Delta(H_1)$ is precisely this line segment.
    \begin{figure}[ht]
    \centering
    \includegraphics[width=0.5\linewidth]{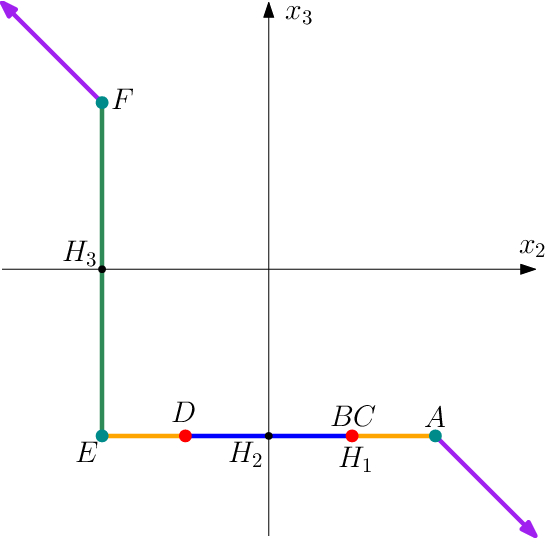}
    \caption{The projection of $\cL(\cM)$ from \cref{fig:realtls} onto the coordinate hyperplane $\{x_1 = -\infty\}$. The colors and labels indicate preimages under this projection.}
    \label{fig:realtls_projection}
\end{figure}
\end{example}

\section{Topology of real tropical linear spaces and their positive parts} \label{sec:topology}

In this section we investigate the topology of real tropical linear spaces and their $s$-positive parts.
We first explicitly define the topology on $\ST^n$ and its related spaces.

Recall that the signed tropical hyperfield $\ST$ can be obtained by gluing two copies of the tropical hyperfield $\TT$ at the point $-\infty$. The topology of $\ST$ is thus the same as that of the real numbers $\RR$, via the homeomorphism
\begin{align*}
\qquad \qquad \qquad \RR &\xlongrightarrow{\simeq} \ST \\
a &\longmapsto 
\begin{cases}
    (\sign(a), \log |a|) &\text{ if } a \neq 0,\\
    -\infty &\text{ if } a = 0.
\end{cases}
\end{align*}
This induces a homeomorphism between the space $\ST^n$ endowed with the product topology and Euclidean space:
$$\ST^n \,\simeq\, \RR^n.$$

The {\bf projective signed tropical space} $\PST^{n-1}$ is obtained from $\ST^n$ by removing the origin $-\bm{\infty} = (-\infty, \dots, -\infty)$ and modding out by (positive) tropical scaling, that is,
    \[
    \PST^{n-1} := (\ST^n \setminus \{\bm{-\infty}\}) \big/\, \ST_{>0} \cdot \mathbf 1. 
    \]
The space $\PST^{n-1}$ is endowed in this way with the quotient topology, which gives a homeomorphism to the $(n-1)$-sphere $S^{n-1}$:
\[
\PST^{n-1} \,\simeq\, (\RR^n\setminus \{\mathbf{0}\}) /\,\RR_{>0} \,\simeq\,S^{n-1}.
\]

Finally, the {\bf real tropical projective space} $\RTP^{n-1}$ is obtained by identifying antipodal points in $\PST^{n-1}$, or equivalently, removing the point $-\bm{\infty}$ from $\ST^n$ and modding out by global tropical scaling and change of sign:
\[
\RTP^{n-1} := (\ST^n \setminus \{\bm{-\infty}\}) \big/ \, \ST^{\times} \cdot \mathbf 1.
\]
Its topology is that of a sphere with antipodal points identified, which is that of (ordinary) real projective space:
\[
\RTP^{n-1} \,\simeq\, S^{n-1} /\pm 1 \,\simeq\, \RP^{n-1}.
\]

\begin{definition}
    Suppose $\calM$ is an oriented valuated matroid on the ground set $[n]$ with corresponding real tropical linear space $\cL = \cL(\calM) \subseteq \ST^n$.
    The space $\cL$ contains the point $-\bm{\infty}$ and is closed under tropical scaling.
    The {\bf projective real tropical linear space} $\PP(\cL)$ is the corresponding space in $\PST^{n-1}$, namely,
    \[
    \PP (\cL) := (\cL \setminus \{\bm{-\infty}\}) \big/\, \ST_{>0} \cdot \mathbf 1 \quad \subseteq \quad \PST^{n-1}.
    \]
    If $s \in \SS^n$ is a non-zero sign vector, we consider the (open and closed) {\bf projective \hbox{$s$-positive} tropical linear spaces}
    \[
    \PP(\cL^s_\circ) = (\cL \cap \ST^s_\circ) \big/\, \ST_{>0} \cdot \mathbf 1 \quad \text{ and } \quad \PP (\cL^s) = ((\cL \cap \ST^s) \setminus \{\bm{-\infty}\}) \big/\, \ST_{>0} \cdot \mathbf 1.
    \]
    Finally, we will also consider the corresponding real projective tropical linear space $\RP(\cL)$ in real tropical projective space $\RTP^{n-1}$:
    \[
    \RP (\cL) := (\cL \setminus \{\bm{-\infty}\}) \big/\, \ST^{\times} \cdot \mathbf 1 \quad \subseteq \quad \RTP^{n-1}.
    \]
\end{definition}

\subsection{Local topology}

We start by investigating the local topology of the $s$-positive tropical linear spaces $\cL^s$ and $\cL^s_\circ$.
As before, for $x \in \ST^n$, we denote the set of zero and non-zero coordinates of $x$ by
\[
Z(x) = \{i\in [n] : x_i = -\infty\} \quad \text{ and } \quad N(x) = \{i\in [n] : x_i \neq -\infty\}.
\]
We use similar notation $Z(t)$ and $N(t)$ for the analogous notions for a sign vector $t \in \SS^n$.
Recall from \eqref{eq:charts} that there is an isomorphism 
\[
\ST^s \cong \TT^{N(s)}
\]
obtained by projecting away the coordinates in $Z(s)$ and ignoring the sign of the coordinates in $N(s)$.
Under this identification, a basic open neighborhood of $x$ in $\ST^s$ looks like
\[
O_{-M, \epsilon}(x) :=  \prod_{i \in Z(x)\setminus Z(s)} [-\infty, -M) \,\, \times \,\, \prod_{i \in N(x)} (x_i-\epsilon, x_i+\epsilon)  \quad \subseteq
\TT^{N(s)} \cong \ST^s
\]
with real numbers $-M \ll 0$ and $0<\epsilon\ll 1$.

The following lemma describes the local structure of a real tropical linear space in an orthant $\ST^s$.

\begin{lemma}\label{lem:openneighbourhood}
Let $\calM$ be an oriented valuated matroid and $s \in \SS^n$. Fix $x \in \ST^s$ and denote $Z = Z(x)$ and $N=N(x)$. For any sufficiently small open neighborhood $O = O_{-M,\epsilon}(x) \subseteq \ST^s$ around $x$, we have 
$$\calL^s(\calM) \cap O = \left(\calL^{s\setminus N}(\calM \setminus N) \times \calL^{s \setminus Z}(\calM / Z) \right) \cap O.$$ 
\end{lemma}

\begin{proof}
By \cref{thm:vector+covector+orth}, a point $y \in O_{-M,\epsilon}(x)$ is in $\calL^s(\calM)$ if and only if it is orthogonal to all vectors $v \in \cV(\calM)$, i.e.,
\begin{align}\label{eq:maxatplusandminus}
    \text{there exist $i,j \in \argmax_{k \in [n]}(v_k^\TT \ttimes y_k^\TT)$ such that $v_i^\SS \ttimes y_i^\SS = -v_j^\SS \ttimes y_j^\SS$.}
\end{align}
If $y$ is in a sufficiently small neighborhood $O_{-M,\epsilon}(x) \subseteq \ST^s$ around $x$ then $y_i \ll y_j$ whenever $i \in Z$ and $j \in N$. 
If a vector $v \in \cV(\calM)$ satisfies $N(v) \cap N \neq \emptyset$, the maximum condition in \eqref{eq:maxatplusandminus} has to be attained at two coordinates in $N$.
From \cref{prop:minors}, this is equivalent to $y$ being orthogonal to the vectors of the contraction $\calM/Z$ (where we extend the ground set to $[n]$ by adding $Z$ back in as coloops).
On the other hand, if $v \in \cV(\calM)$ satisfies $N(v) \subseteq Z$ then the maximum condition in \eqref{eq:maxatplusandminus} is attained at two coordinates in $Z$.
Again using \cref{prop:minors}, this is equivalent to $y$ being orthogonal to vectors in the $\calM\setminus N$ (again extending the ground set to $[n]$).
This gives the desired result.
\end{proof}

As a corollary of \cref{lem:openneighbourhood}, we can obtain an analogous result for projective real tropical linear spaces.
In the following, we denote the open cone over a topological space $X$ by 
$$\Cone(X) = ([0,1) \times X)/\!\sim,$$ 
where $\sim$ collapses $\{0\} \times X$ to a point (with the convention that the cone over the empty set is a point).
We also let $B^k$ denote the $k$-dimensional (open) unit ball.

\begin{corollary}\label{cor:topologyopenneighbourhood}
    Let $\calM$ be a rank-$d$ oriented valuated matroid and $s \in \SS^n$ a non-zero sign vector.
    Let $\bar x \in \PP(\calL^s(\calM)) \subseteq \PST^s$ and denote $Z = Z(\bar x)$ and $N=N(\bar x)$. For any sufficiently small open neighborhood $\bar O \subseteq \PST^s$ around $\bar x$, there is a homeomorphism
    \begin{equation}\label{eq:localhomeomorphism}
    \PP(\calL^s(\calM)) \cap \bar O \,\,\simeq\,\, \Cone(\,\mathbb P(\calL^{s\setminus N}(\calM \setminus N))\,) \times B^{d-\rk(Z)-1} \, .
    \end{equation}
    This homeomorphism sends the point $\bar x$ to the point $({\bm p}, {\bm 0})$, where ${\bm p}$ is the vertex of the cone in the first factor.
\end{corollary}
\begin{proof}
    Take $x \in \calL^s(\calM)$ a representative in the class of $\bar x \in \PP(\calL^s(\calM))$. \cref{lem:openneighbourhood} says that, for any sufficiently small open neighborhood $O = O_{-M,\epsilon}(x)$, the set $\calL^s(\calM) \cap O$ decomposes as the Cartesian product
    $$\left( \calL^{s\setminus N}(\calM \setminus N) \,\,\cap\,\, [-\infty, -M)^{Z\setminus Z(s)} \right) \times \left( \calL^{s\setminus Z}(\calM / Z) \,\,\cap\,\, \prod_{i \in N} (x_i-\epsilon, x_i+\epsilon)\right).$$
    In the first factor, the space $\calL^{s\setminus N}(\calM \setminus N)$ lives inside $\ST^{s\setminus N} \cong \TT^{Z \setminus Z(s)} \times \{-\infty\}^{Z(s)}$ and has a lineality space containing the line $\RR \cdot {\bf 1}$. 
    Intersecting it with $[-\infty, -M)^{Z\setminus Z(s)}$ thus results in a topological space homeomorphic to $\Cone(\,\mathbb P(\calL^{s\setminus N}(\calM \setminus N))\,)$, where the vertex of the cone is ${\bm p} = \{-\infty\}^Z$.
    
    By \eqref{eq:star+local}, the second factor is homeomorphic to the star $\Starr_{x\setminus Z}( \calL^{s\setminus Z}(\calM / Z) )$ for sufficiently small $\epsilon$.
    By \cref{prop:star}, this is equal to the $(s\setminus Z)$-positive Bergman fan $\calB^{s\setminus Z}(\init^\SS_{x \setminus Z}(\calM/Z))$. 
    By \cref{thm:bergman+topology}, this is homeomorphic to $B^{d-\rk(Z)-1} \times \RR$.
    We thus have $$\calL^s(\calM) \cap O \,\,\simeq\,\, \Cone(\,\mathbb P(\calL^{s\setminus N}(\calM \setminus N))\,) \times B^{d-\rk(Z)-1} \times \RR.$$
    Taking the image of this neighborhood in $\PST^s$ gives the desired result.
\end{proof}

\subsection{Global topology}

We are now ready to study the global topology of $\cL$ and its projective counterparts.
We do this by first studying the topology of the $s$-positive parts $\cL^s$ and $\cL^s_\circ$, and then piecing these together.

We start by establishing the homotopy type of $\PP(\cL^s)$.
Recall from \Cref{cor:L^s-contractible} that $\cL^s$ is contractible; we show that contractibility is preserved when passing to the projectivization.
This is a general result about tropical cones in $\TT^n$. 

\begin{proposition} \label{prop:proj-contractible}
    Let $K \subseteq \TT^n$ be a non-empty tropical convex cone, and
    \[
    \PP(K) = (K \setminus \{\bm{-\infty}\}) \big/\, \RR \cdot \bm{1} \,\subseteq\, (\TT^n \setminus\{\bm{-\infty}\}) \big/\,\RR \cdot \bm{1}
    \]
    its projectivization.
    Then $\PP(K)$ is contractible.
\end{proposition}
\begin{proof}
    We define the map
\[
\iota \colon \PP(K) \longrightarrow K \, , \quad\qquad \bar x \longmapsto x - \log\Big(\sum_{j=1}^n e^{x_j}\Big)\cdot \bm 1 \, .
\]
Intuitively, $\iota$ assigns to $\bar x \in \PP(K)$ its unique representative $x \in K$ such that $\sum_{j=1}^n e^{x_j} = 1$.
As $K$ is a tropical cone, it is closed under tropical scalings, and so $\iota(\bar x)$ is indeed contained in $K$ for any $\bar x \in \PP(K)$.
Moreover $\iota$ does not depend on the choice of representative:
\begin{align*}
\iota(x + \lambda \cdot \bm 1)_k &= x_k + \lambda - \log\Big(\sum_{j=1}^n e^{x_j + \lambda}\Big) = x_k + \lambda - \log\Big(e^\lambda \cdot \sum_{j=1}^n e^{x_j}\Big)\\
&=x_k + \lambda -\log(e^\lambda) - \log\Big(\sum_{j=1}^n e^{x_j}\Big) = \iota(x)_k \, ,
\end{align*}
hence $\iota$ is well defined.
Since $e^x$ is a continuous function from $\RR \cup \{-\infty\}$ to $\RR_{\geq 0}$ and $\log$ its continuous inverse, it follows that $\iota$ is continuous.

Now fix some $p \in K \setminus \{\bm{-\infty}\}$.
Using the homotopy equivalence $\eta_p$ defined in \eqref{eq:homotopy}, we define
\begin{align*}
\theta_{p} \colon [0,1] \times \PP(K) &\longrightarrow \PP(K) \\
(t,\bar{q}) &\longmapsto \overline{\eta_{p}(t, \iota(\bar q))} \, .
\end{align*}
As both $\eta$ and $\iota$ are continuous, it follows that $\theta_{p}$ also is.
Moreover, it follows from the definition of $\eta_p$ that for any $\bar q \in \PP(K)$, we have $\theta_{p}(0,\bar{q}) = \bar{q}$, $\theta_{p}(1,\bar q) = \bar p$, and $\theta_{p}(t,\bar q) \in \PP(K)$ for all $t \in [0,1]$.
As such, $\theta_{p}$ is a homotopy equivalence between $\PP(K)$ and $\{\bar{p}\}$, hence $\PP(K)$ is contractible.
\end{proof}

\begin{corollary}\label{cor:proj-L^s-contractible}
    Let $\cL$ be a real tropical linear space and $s \in \SS^n$ such that $\PP(\cL^s) \neq \emptyset$.
    Then $\PP(\cL^s)$ is contractible.
\end{corollary}
\begin{proof}
    Since $\cL^s$ is a tropical convex cone by \Cref{cor:L^s-contractible}, the statement follows directly from \Cref{prop:proj-contractible}.
\end{proof}

To get a handle on the actual topology of real tropical linear spaces, we make use of the following notion.  
A {\bf regular CW complex} is a stratified Hausdorff topological space $X = \bigsqcup_{\alpha \in Q} X_\alpha$ satisfying the following properties:
    \begin{enumerate}
        \item For each $\alpha \in Q$, there is a homeomorphism from the closure $\overline{X_\alpha}$ to a closed ball $\overline B$, which sends $X_\alpha$ to the interior of $\overline B$.
        \item For each $\alpha \in Q$, there is $Q_\alpha \subseteq Q$ such that $\overline{X_\alpha} = \bigsqcup_{\beta \in Q_\alpha} X_\beta$.
    \end{enumerate}
    The {\bf face poset} of $X$ is the poset $(Q, \preceq)$ where $\beta \preceq \alpha$ if and only if $X_\beta \subseteq \overline{X_\alpha}$.

We are now ready to prove our main theorems in the paper.

\begin{theorem}\label{thm:maintopology}
    Let $\calM$ be a rank-$d$ oriented valuated matroid on $[n]$ with real tropical linear space $\cL = \cL(\calM) \subseteq \ST^n$.
    Let $s \in \SS^n$ be a sign vector such that $\PP(\cL^{s}_\circ) \neq \emptyset$. 
    The decomposition
    \begin{equation}\label{eq:stratification}
        \PP(\cL^s) = \bigsqcup_{\substack{t \in \cV^*(\cM^\SS)\\{\bf 0} \neq t \preceq s}} \PP(\cL^{t}_\circ)
    \end{equation}
    gives $\PP(\cL^s)$ the structure of a regular CW complex.
    Moreover, $\PP(\cL^s)$ is homeomorphic to a $(d-\rk(\zero(s))-1)$-dimensional closed ball, with interior corresponding to $\PP(\cL^{s}_\circ)$.
\end{theorem}
\begin{proof}
Recall from \cref{prop:pushforward-covectors} that $\cL^\SS$, the set of sign vectors that appear in $\cL$, is exactly $\cV^*(\cM^\SS)$, the set of covectors of $\cM^\SS$.
\cref{cor:Ls-non-empty-s-covector} directly gives that $\PP(\cL^t_\circ)$ is non-empty if and only if $t \in \cV^*(\cM^\SS)$ and $t \neq {\bf 0}$.

We first note that for any $t \in \cV^*(\cM^\SS)$, the space $\PP(\cL^t)$ is the closure of $\PP(\cL^{t}_\circ)$.
Indeed, since $\cL^t = \cL \cap \ST^t$, the space $\PP(\cL^t)$ is closed, and thus $\PP(\cL^t) \supseteq \overline{\PP(\cL^{t}_\circ)}$. 
For the reverse inclusion, fix $w \in \PP(\cL^{t}_\circ)$, and take any $v \in \PP(\cL^t)$. 
We have $v^\SS \preceq t = w^\SS$.
By \cref{cor:L^s-contractible}, for any $c \in \RR_{\leq 0}$ the point
$v_c = v \tplus c \ttimes w$ is an element of $\PP(\cL^{t}_\circ)$.
When $c$ tends to $-\infty$, the point $v_c$ tends to $v$, proving the claim.

To prove the theorem, we proceed by induction on the rank $d$. 
If $d=1$, the underlying oriented matroid $\calM^\SS$ must consist of only loops and a single equivalence class of parallel elements.
This implies that the real tropical linear space $\cL$ consists of the $\TT$-multiples of a single vector $v \in \ST^n$ and its negative $-v \in \ST^n$, with $v \neq \bm{-\infty}$.
The sign vector $s$ must then be equal to one of $\pm v^\SS$,
its zero set $\zero(s)$ is the set of all loops, and $\PP(\cL^s) = \PP(\cL^s_\circ)$ is a single point. The claim thus holds in this base case.

Assume now $d \geq 2$. Consider the coordinate subspace 
$$F_{{\zero}(t)} := \{x \in \ST^n : x_i = -\infty \text{ for all } i \in {\zero}(t)\}.$$
Note that for any covector $t \in \cV^*(\cM^\SS)$ we have $\PP(\cL^{t}) = \PP(\cL^{t}\cap F_{{\zero}(t)})$. 
By \cref{prop:minors}, the space $\cL\cap F_{{\zero}(t)} \subseteq \ST^n$ is the real tropical linear space associated to the oriented valuated matroid $\calM/{\zero}(t)$ where we extend the ground set back to $[n]$ by adding the elements of $\zero(t)$ in as loops. 
In the case that $t \preceq s$ but $t \neq s$, this matroid has rank strictly less than $d$, as $t$ is not a maximal covector and hence not all the elements of $\zero(t)$ can be loops in $\calM$.
We can thus apply our induction hypothesis to $\calM/{\zero}(t)$ and conclude that the closure of $\PP(\cL^{t}_\circ)$, equal to $\PP(\cL^t)$, is homeomorphic to a closed ball $\overline B$ via a homeomorphism that sends its interior $\PP(\cL^{t}_\circ)$ to the open ball $B$. 
It follows that the decomposition 
\begin{equation}\label{eq:boundarystratification}
    \PP(\cL^s) \setminus \PP(\cL^{s}_\circ) = \bigsqcup_{\substack{t \in \cV^*(\cM^\SS)\\{{\bf 0} \neq t \preceq s \, , \, t \neq s}}} \PP(\cL^{t}_\circ)
\end{equation}
is a regular CW complex.

The face poset of this complex is the open interval $(\bm{0},s)$ in the big face lattice of $\cM^\SS$, the set of covectors $t$ of the oriented matroid $\calM^\SS$ that lie strictly between the covector $(0,\dots, 0)$ and $s$.
By \cref{thm:face+lattice+topology}, this poset is the face lattice of a regular cell decomposition of a $(d-\rk(\zero(s))-2)$-dimensional sphere. 
The topology of a regular CW complex is determined by its face poset \cite{Bjorner1984}, so $\PP(\cL^s) \setminus \PP(\cL^{s}_\circ)$ is homeomorphic to a $(d-\rk(\zero(s))-2)$-dimensional sphere.

We now show that $\PP(\cL^s)$ is a $(d-\rk(\zero(s))-1)$-dimensional topological manifold, with boundary equal to $\PP(\cL^s) \setminus \PP(\cL^{s}_\circ)$.
Take $\bar x \in \PP(\cL^s)$ and denote $Z = Z(\bar x)$ and $N=N(\bar x)$.  \cref{cor:topologyopenneighbourhood} describes a local neighborhood of $\PP(\cL^s)$ around $\bar x$. 
If $\bar x$ lies in $\PP(\cL^s_\circ)$ then $\bar{x} ^\SS = s$.
In this case, the first factor in the right hand side of \eqref{eq:localhomeomorphism} is a point, and thus, locally around $\bar x$, the space $\PP(\cL^s)$ is homeomorphic to a $(d-\rk(Z(s))-1)$-dimensional ball.
Now, if $\bar x$ lies in $\PP(\cL^s) \setminus \PP(\cL^s_\circ)$,
the rank of the matroid $\calM \setminus N$ is between $1$ and $d-1$.
We can thus use induction to conclude that $\mathbb P(\calL^{s\setminus N}(\calM \setminus N))$ is homeomorphic to a closed ball of dimension $\rk(\calM \setminus N) - \rk (Z(s\setminus N))-1 = \rk(Z) - \rk(Z(s)) -1$.
\cref{eq:localhomeomorphism} then says that, locally around $\bar x$, the space $\PP(\cL^s)$ is homeomorphic to 
\begin{equation*}
    \PP(\cL^s) \,\,\simeq\,\, \Cone(\bar B^{\rk(Z)-\rk(Z(s))-1}) \times B^{d-\rk(Z)-1}. 
\end{equation*}
Since the closed ball $\bar B^{\rk(Z)-\rk(Z(s))-1}$ is homeomorphic to a closed hemisphere of the sphere $S^{\rk(Z)-\rk(Z(s))-1}$, the open cone over this ball is homeomorphic to the closed halfspace $\RR_{\geq 0} \times  \RR^{\rk(Z)-\rk(Z(s))-1}$.
We conclude that $\PP(\cL^s)$ is locally homeomorphic to 
\begin{align*}
    \PP(\cL^s) & \,\,\simeq\,\, \RR_{\geq 0} \times  \RR^{\rk(Z)-\rk(Z(s))-1} \times B^{d-\rk(Z)-1} \\
    & \,\,\simeq\,\, \RR_{\geq 0} \times  \RR^{d-\rk(Z(s))-2}.
\end{align*}
This shows that $\PP(\cL^s)$ is a $(d-\rk(\zero(s))-1)$-dimensional topological manifold with boundary $\PP(\cL^s) \setminus \PP(\cL^{s}_\circ)$.

Finally, recall that the space $\PP(\cL^s)$ is contractible by \cref{cor:proj-L^s-contractible}.
We thus have that $\PP(\cL^s)$ is a compact contractible $(d-\rk(\zero(s))-1)$-dimensional topological manifold with boundary, whose boundary $\PP(\cL^s) \setminus \PP(\cL^{s}_\circ)$ is homeomorphic to a $(d-\rk(\zero(s))-2)$-dimensional sphere.
This implies that $\PP(\cL^s)$ is homeomorphic to a $(d-\rk(\zero(s))-1)$-dimensional closed ball $\overline B$ \cite[Theorem 10.3.3(ii)]{Davis2008}; an argument using the (generalized) Poincar\'e conjecture appears, for instance, in \cite[Theorem 3.10]{GalashinKarpLam2022}. This homeomorphism must restrict to a homeomorphism from its interior $\PP(\cL^{s}_\circ)$ to the interior of $\overline B$. The theorem statement follows. 
\end{proof}

We record as a corollary the topology of the corresponding $s$-positive real tropical linear space in $\ST^n$.

\begin{corollary}\label{cor:conepositive}
    Let $\calM$ be a rank-$d$ oriented valuated matroid on $[n]$ with real tropical linear space $\cL \subseteq \ST^n$.
    Let $s \in \SS^n$ be a sign vector such that $\cL^{s}_\circ \neq \emptyset$. 
    Then we have a homeomorphism
    $$\cL^s \,\,\simeq\,\, (\RR_{\geq 0})^{d-\rk(\zero(s))}.$$
\end{corollary}
\begin{proof}
    By \cref{thm:maintopology}, the projective $s$-positive tropical linear space $\PP(\cL^s)$ is homeomorphic to a $(d-\rk(\zero(s))-1)$-dimensional closed ball. The space $\cL^s$ is an open cone over it (with vertex $\bm{-\infty}$).
\end{proof}

We conclude by establishing the global topology of real tropical linear spaces.

\begin{theorem}\label{thm:globaltopology}
    Let $\calM$ be a rank-$d$ oriented valuated matroid on $[n]$ with real tropical linear space $\cL \subseteq \ST^n$.  
    The decomposition
    \begin{equation}\label{eq:globalstratification}
        \PP(\cL) = \bigsqcup_{\substack{t \in \cV^*(\cM^\SS)\\t \neq {\bf 0}}} \PP(\cL^{t}_\circ)
    \end{equation}
    gives $\PP(\cL)$ the structure of a regular CW complex homeomorphic to a $(d-1)$-dimensional sphere.
    Consequently, we also have homeomorphisms
    \[
    \cL \,\,\simeq\,\, \RR^{d} \qquad \quad \text{and} \qquad \quad \RP(\cL) \,\,\simeq\,\, \RP^{d-1}.
    \]
\end{theorem}
\begin{proof}
    \cref{thm:maintopology} ensures that the decomposition of $\PP(\cL)$ in \eqref{eq:globalstratification} is a regular CW complex.
    The topology of $\PP(\cL)$ thus depends only on the corresponding poset of cells \cite{Bjorner1984}, which is equal to the face lattice $\cF(\cM^\SS)$ of all covectors of $\calM^\SS$ after removing its top and bottom elements.
    By \cref{thm:face+lattice+topology}, this is the face poset of a regular cell decomposition of a $(d-1)$-dimensional sphere, as desired.
    The claimed homeomorphisms for $\cL$ and $\RP(\cL)$ follow, since $\cL$ is an open cone over $\PP(\cL)$ and $\RP(\cL)$ is the quotient of $\PP(\cL)$ under antipodal action.
\end{proof}

\begin{remark}\label{rem:topologicalrepresentation}
    As mentioned earlier, \cref{thm:globaltopology} connects to the {topological representation theorem} for oriented matroids. Indeed, if $\cM$ is a loopless rank-$d$ oriented valuated matroid on $[n]$ with real tropical linear space $\cL \subseteq \ST^n$, the coordinate sections
    \[
    H_i=\SetOf{x\in \cL}{x_i=-\infty}, \qquad i=1,\dots,n,
    \]
    form a central arrangement of $n$ piecewise-linear pseudohyperplanes in $\cL\simeq\RR^d$, with positive and negative sides determined by the corresponding coordinate signs. The sign vectors of the faces of this arrangement are precisely the covectors of the oriented matroid $\cM^\SS$, so the arrangement represents $\cM^\SS$; see \cref{ex:pushforward}. This extends a similar coordinate-section description of real Bergman fans in the trivially valued case in \cite[Chapter 2]{Celaya} and \cite[Proposition 3.4(3)]{RRSpatchworking}. While a non-trivial valuation can change the polyhedral geometry of the real tropical linear space, its coordinate stratification retains the incidence data of the underlying oriented matroid.
\end{remark}

\bibliographystyle{alpha}
\bibliography{biblio}

\end{document}